\documentclass[11pt]{amsart}
\usepackage{amssymb,euscript,tikz,units}

\usepackage[colorlinks, linkcolor=blue, anchorcolor=blue, citecolor=blue]{hyperref}

\usepackage{subcaption}

\usepackage{verbatim}
\usepackage[nameinlink]{cleveref}
\usepackage{colonequals}
\usepackage{tikz}
\usepackage{enumerate}
\usepackage[justification=centering]{caption}
\usepackage{amsfonts,amssymb,amsmath,amsthm,amscd}

\allowdisplaybreaks

\numberwithin{equation}{section}

\newcommand{\dvol}{\mathrm{dvol}}
\newcommand{\df}{\mathrm{d}}

\newcommand{\zerotrace}{{}^0\!\operatorname{Tr}}
\newcommand{\avgzerotrace}[1]{%
  \frac1g\mathbb E_{\mathrm{WP}}^{g,n}\left[\zerotrace\bigl(#1\bigr)\right]}

\theoremstyle{plain}
\newtheorem{theorem}{Theorem}[section]
\newtheorem{corollary}[theorem]{Corollary}
\newtheorem{proposition}[theorem]{Proposition}
\newtheorem{lemma}[theorem]{Lemma}

\newtheorem{remark}[theorem]{Remark}

\newtheorem*{thm*}{Theorem}

\theoremstyle{definition}

\theoremstyle{remark}

\newtheorem*{rem*}{Remark}
\newtheorem*{def*}{Definition}
\newtheorem*{con*}{Construction}
\newtheorem*{definition*}{Definition}

\newcommand{\be}{\begin{equation}}
\newcommand{\ene}{\end{equation}}
\newcommand{\br}{\begin{remark}}
\newcommand{\er}{\end{remark}}
\newcommand{\bl}{\begin{lem}}
\newcommand{\el}{\end{lem}}
\newcommand{\bcor}{\begin{cor}}
\newcommand{\ecor}{\end{cor}}
\newcommand{\bpro}{\begin{pro}}
\newcommand{\epro}{\end{pro}}
\newcommand{\ben}{\begin{enumerate}}
\newcommand{\een}{\end{enumerate}}
\newcommand{\bp}{\begin{proof}}
\newcommand{\ep}{\end{proof}}
\newcommand{\bpo}{\begin{pro}}
\newcommand{\epo}{\end{pro}}
\newcommand{\beq}{\begin{equation*}}
\newcommand{\eeq}{\end{equation*}}
\newcommand{\bear}{\begin{eqnarray}}
\newcommand{\eear}{\end{eqnarray}}
\newcommand{\beqar}{\begin{eqnarray*}}
\newcommand{\eeqar}{\end{eqnarray*}}
\newcommand{\bt}{\begin{theorem}}
\newcommand{\et}{\end{theorem}}
\newcommand{\bex}{\begin{excer}}
\newcommand{\eex}{\end{excer}}

\makeatletter

\newcommand{\Rmnum}[1]{\expandafter\@slowromancap\romannumeral #1@}
\makeatother

\title[Nearly optimal spectral gaps]{Nearly optimal spectral gaps for random hyperbolic surfaces with not many cusps}

\author[Y. He]{Yuxin He}
\address{School of Mathematical Sciences, Tel Aviv University,
  Tel Aviv, Israel}
\email[(Y. He)]{yuxinh@tauex.tau.ac.il}

\author[W. Hide]{Will Hide}
\address{Mathematical Institute, University of Oxford, Oxford, UK}
\email[(W. Hide)]{william.hide@maths.ox.ac.uk}

\author[D. Macera]{Davide Macera}
\address{Institute for Applied Mathematics, University of Bonn,
  Bonn, Germany}
\email[(D. Macera)]{macera@iam.uni-bonn.de}

\author[J. Thomas]{Joe Thomas}
\address{Department of Mathematical Sciences, Durham University, UK}
\email[(J. Thomas)]{joe.thomas@durham.ac.uk}

\author[Y. Wu]{Yunhui Wu}
\address{Yau Mathematical Sciences Center and Department of
  Mathematical Sciences, Tsinghua University, Beijing, China}
\email[(Y. Wu)]{\detokenize{yunhui_wu@mail.tsinghua.edu.cn}}

\author[H. Zhang]{Haohao Zhang}
\address{Beijing International Center for Mathematical Research,
  Peking University, Beijing, China}
\email[(H. Zhang)]{mathcnzhh@gmail.com}

\date{\today}
\begin{document}

\begin{abstract}
We prove that if \(n=o(\sqrt{g})\), then for every fixed \(\epsilon>0\),  as \(g\to\infty\), a Weil-Petersson random hyperbolic surface of genus \(g\) with \(n\) cusps has no Laplacian eigenvalues in \(\left(0,\frac14-\epsilon\right)\). In fact, we show that $\epsilon$ can be taken to be polynomial in $(1+n^2)/g$.
\end{abstract}
\maketitle
\tableofcontents
\section{Introduction}

Let $X$ be a complete, connected hyperbolic surface of finite area,
with genus $g$ and $n$ cusps, and let $\Delta_X$ be its non-negative
Laplacian. The constant functions give the eigenvalue $0$ with
multiplicity one. When $n\geq1$, the Laplacian spectrum $\operatorname{Spec}(\Delta_X)$ consists of absolutely continuous spectrum $[\frac{1}{4},+\infty)$ and discrete eigenvalues in $[0,+\infty)$.
The spectral gap is defined as the infimum of
$\operatorname{Spec}(\Delta_X)\setminus\{0\}$.
Thus for a cusped surface, the spectral gap is $\frac{1}{4}$ unless the smallest nonzero discrete eigenvalue $\lambda_1(X)$ exists and is smaller than $\frac{1}{4}$. For a closed surface, the spectral gap is just the first  nonzero eigenvalue $\lambda_1(X)$.

Let $\mathcal M_{g,n}$ be the moduli space of hyperbolic surfaces
of genus $g$ with $n$ labelled cusps. That is, the collection of such surfaces identified up to isometry.
The Weil--Petersson metric has finite volume $V_{g,n}$ on $\mathcal M_{g,n}$,
and hence induces a probability measure on $\mathcal M_{g,n}$.
We write $\mathbb P_{\mathrm{WP}}^{g,n}$ and
$\mathbb E_{\mathrm{WP}}^{g,n}$ for the corresponding probability
and expectation.
In this paper, we study the spectral gap of a Weil--Petersson
random surface as the genus tends to infinity while the number
of cusps may grow at the same time.

Our main result is the following near optimal spectral gap for random non-compact hyperbolic surfaces, addressing Shen-Wu's conjecture \cite[Conjecture 4]{SW}, which asserts that if \(n=o(\sqrt{g})\), then for any fixed \(\epsilon>0\),  as \(g\to\infty\), a Weil-Petersson random hyperbolic surface of genus \(g\) with \(n\) cusps has no Laplacian eigenvalues in \(\left(0,\frac14-\epsilon\right)\). More precisely, we prove
\begin{theorem}\label{thm:main}
There exists $c>0$ such that if $n=n(g)=o(\sqrt g)$, then
$$
\lim_{g\to\infty}
\mathbb P_{\mathrm{WP}}^{g,n}
\left(
\operatorname{Spec}(\Delta_X)\cap
\left(0,\frac14-\left(\frac{1+n^2}{g}\right)^c\right)=\varnothing
\right)=1.
$$
\end{theorem}
This result is sharp in the following sense:
\begin{enumerate}
    \item If $n \asymp \sqrt{g}$ then a hyperbolic surface has an arbitrarily small positive eigenvalue with positive asymptotic ($g\to\infty$) probability (dependent on the constant of proportionality and the size of the desired eigenvalue) \cite[Theorem 2]{SW}.
    \item If $\sqrt{g}\ll n \ll g$ then a hyperbolic surface has at least one \cite[Theorem 1]{SW} and in fact at least linearly many in $\frac{n^2}{g}$ \cite[Theorem 1.10]{GT26} arbitrarily small eigenvalues asymptotically ($g\to\infty$) almost surely.
    \item There exists $C>0$ such that the spectral gap of a hyperbolic surface is bounded by $C\frac{g+1}{n}$ \cite{Zog}, so if $n\gg g$, a surface always has an arbitrarily small eigenvalue. In fact such surfaces always have linearly many in $g+n$ small eigenvalues \cite[Theorem 1.3]{HT}.
\end{enumerate}


\subsection{Prior spectral gap results in the Weil--Petersson model}

For closed surfaces, i.e., $n\equiv 0$, Mirzakhani \cite{MirGrowth} proved that a
Weil--Petersson random surface has a uniform positive spectral
gap $0.00247$ with probability tending to $1$ as $g\to\infty$. This was improved independently by
Wu and Xue \cite{WX} and Lipnowski and Wright \cite{LW} to $3/16-\epsilon$ for any fixed
$\epsilon>0$. 

In a series of works, Anantharaman and Monk \cite{AM23for2/9,AMoptimal} 
established the asymptotically near-optimal lower bound $1/4-\epsilon$. Subsequently, Hide, Macera and Thomas \cite{HMT} gave a new proof
of this result which also has a polynomially decaying error rate $1/4-O(g^{-c})$. This new proof combined ideas from recent breakthroughs in the strong convergence of random representations and matrices (the polynomial method of \cite{CGVT,MPvH}) with the Selberg trace formula, and forms the basis of our approach to Theorem \ref{thm:main} (see Section \ref{sec:proof_sketch}).

In our present setting of surfaces with cusps, the growth of $n$ introduces an
additional dependency into the spectral gap estimates. The first uniform Weil--Petersson spectral gap result here is due to Hide \cite{Hide} who proved using trace formulae methods that if $n=O(g^\alpha)$ for a fixed
$\alpha\in[0,1/2)$, then there is asymptotically almost surely a uniform spectral gap which degenerates (tends to $0$) as $\alpha\to\frac{1}{2}$.
 This was improved by Shen and Wu \cite[Theorem 3]{SW} through studying the Cheeger constant (extending the method of Mirzakhani \cite{MirGrowth}) to obtain a uniform, non-degenerating, positive
spectral gap when $n=o(\sqrt g)$.

Prior to Theorem \ref{thm:main}, the state of the art is due to He, Wu and Xue \cite{HWX} where the uniform lower bound is improved to
$$
\lim_{g\to\infty}
\mathbb P_{\mathrm{WP}}^{g,n}
\left(
\operatorname{Spec}(\Delta_X)\cap
\left(0,\frac14-\left(\frac{1}{6(1-\alpha)}\right)^2-\epsilon\right)
=\varnothing
\right)=1,
$$
for $n=O(g^\alpha)$ for $\alpha< \frac{1}{2}.$
This lower bound tends to $5/36-\epsilon$ as
$\alpha\to1/2$, and hence remains uniformly positive.

For other regimes of the number of cusps compared to genus, we refer to the sharpness remarks after Theorem \ref{thm:main} above.







\subsection{Related works on the Weil--Petersson model}

Aside from spectral gaps, there have been many other aspects of Weil--Petersson random surfaces studied in the literature. For example their geometry through lengths of pants decompositions \cite{GPY}, Poisson laws for geodesic length distributions \cite{MP,HTspheres,GT26}, systole lengths \cite{NWX,PWX,HSWX,LP26,GaoWangWuFilling}, (prime) geodesic counting \cite{WXPGT,RudnickPGT,RudnickHomology,LeungPGT,PiraniHomology} and Brownian loop measure \cite{HouWuLoop}.

Also, other spectral properties such as Weyl laws \cite{Monk,Gong,Meriaz}, eigenfunction delocalization \cite{LMS,LMScusps,GLMST,ThomasDeloc}, bulk eigenvalue statistics \cite{RudnickGOE,RWCLT,MM,RWAS} and Laplacian determinants \cite{NaudDet,HWDet} have been studied.

Many of these results rely on understanding asymptotic behaviors of Weil-Petersson volumes such as \cite{MZ,AM,HTn,HMT,GT26}.

\subsection{Nearly optimal spectral gaps for other random models}

Aside from the Weil--Petersson model, near-optimal spectral gap results have also been obtained in other random surface models. 

The first near-optimal relative spectral gap result originates in the uniform model on degree $n$ random covers of a fixed base surface due to Hide and Magee \cite{HM} for a finite-area non-compact base surface. This also provided the first existence result for a sequence of closed surfaces with growing genus and near optimal spectral gap. 

For closed surfaces in this model, the first uniform relative spectral gap result is due to Magee, Naud and Puder \cite{MNP} and a near optimal relative spectral gap result as a consequence of strong convergence for surface groups was obtained by Magee, Puder and van Handel \cite{MPvH}. An explicit polynomial rate at the edge was subsequently attained in \cite{HMTcovers}. For covers of Schottky surfaces see \cite{MN20,CMN} and of geometrically finite negatively curved surfaces see \cite{Moy25,HMN,BMP}.

Brooks and Makover \cite{BM} also introduced a random surface model obtained
by gluing ideal triangles and taking conformal compactifications. In their article, they established a non-explicit uniform spectral gap. The corresponding near-optimal spectral result was obtained by Shen and Wu in \cite{SWBM}. 



\subsection{Proof sketch of Theorem \ref{thm:main}}
\label{sec:proof_sketch}
Our proof entails studying the trace of a smooth cut-off of the Laplacian that is localized on the spectrum below $\frac{1}{4}$. This is done through the Selberg trace formula (see Section \ref{sec:trace formula}) for non-compact surfaces. 

We follow the approach taken by Hide, Macera and Thomas \cite{HMT} for closed surfaces, which imports ideas from the polynomial method for proving strong convergence of random matrices and group representations due to Chen, Garza-Vargas, Tropp and van Handel \cite{CGVT} and Magee, Puder and van Handel \cite{MPvH}.
Its application here requires uniform control of the number
of cusps in the genus expansions, together with a treatment
of the continuous spectrum.

The starting point is to take a function $f$ of $\sqrt{\Delta_X-1/4}$ that turns it into a bounded operator and amplifies the size of the eigenvalues below $\frac{1}{4}$ so that they are distinguishable from the spectrum above it, see Section \ref{sec:trace formula}. The idea is to compose this with a smooth counting function $h$ that localises on the spectrum below $\frac{1}{4}-\epsilon$.

We study the normalized Weil--Petersson expectation of the $0$-trace of
$h(f(\sqrt{\Delta_X-1/4}))$. Section \ref{sec:trace formula} defines
the $0$-trace and uses the positive and negative parts of the
scattering contribution to extend it from polynomial to continuous
$\widetilde h$, with $h=x\widetilde h$.

The main reason for using the $0$-trace rather than the usual trace is that it cancels out the addends in the Selberg trace formula that depend on the  scattering matrix (see \eqref{eq:corrected-geometric-definition}) while maintaining control on the spectral gap. Given the nontrivial dependency of the scattering matrix on the surface, it isn't clear a priori whether the terms in the trace formula that depend on it have a Gevrey-class genus expansion, which is required for the polynomial method to work. Taking the $0$-trace eliminates this problem.

We expand the average $0$-trace in powers of $g^{-1}$. The main
difficulty is to expand the expectation of the geodesic term in the trace
formula. For  $h(x)=x^t$, this term is
$$
\mathbb E_{\mathrm{WP}}^{g,n}\left[
  \sum_{\gamma\in\mathcal P(X)}G_t(\ell_\gamma)\right],
 \qquad
 G_t(\ell)=\sum_{m\geq1}
 \frac{\ell\,\widehat{f}^{*t}(m\ell)}{2\sinh(m\ell/2)},
$$
with the convolutions of $\widehat{f}$ naturally arising as the Fourier transform of powers of $f$. Here $\mathcal{P}(X)$ is the collection of primitive, oriented closed geodesics on the surface and the sum over $m$ captures their iterates. The $\ell_\gamma$ is the length of the geodesic.

The choice of $f$ will be such that $\hat{f}$ is supported on $[-1,1]$ and so in this sum, we only consider geodesics $\gamma$ and their $m$th iterates with $m\ell_\gamma\leq t$. To obtain an expansion for this geometric sum, we will apply Mirzakhani's integration formula \cite{MirInt} and a conditional expectation variant of it to convert this expectation into an integral involving Weil--Petersson volumes of moduli spaces of bordered hyperbolic surfaces. The required expansions of these volumes feature in the work of Hide, Macera and Thomas \cite{HMT} after some bookkeeping of the error dependencies on the number of cusps and boundaries. 

What results is an expansion for the moments (see Theorem \ref{thm:moments}) of the form
$$\begin{aligned}
 &\left|\avgzerotrace{f^t(\sqrt{\Delta_X-1/4})}
          -\sum_{j=0}^k\frac{a_{j,n}^t}{g^j}\right|\\
 &\qquad\leq (Ck)^{Ck}\left(\frac{n+1}{g}\right)^{k+1},\\
  &k>t\geq1,\quad g\geq C(n+1)k^C,
 \end{aligned}
$$
with coefficients independent of $g$. We apply the Markov brothers'
inequality \cite[(4.2)]{MdS} to the resulting polynomial in $1/g$, then use a Chebyshev
expansion to pass to smooth tests in Proposition
\ref{prop:smooth-master-loss}:
\begin{equation}\label{eq:desired-expansion}
\begin{aligned}
    &\left|\avgzerotrace{h(f(\sqrt{\Delta_X-1/4}))}-v_{0}(h)-\frac{1}{g}v_{1,n}(h)\right|\\
    &\leq \frac{C(h)(1+n^2)}{g^2}.
\end{aligned}
\end{equation}
This is where the ideas from the polynomial method are used; particularly the extension due to Magee, Puder and van Handel \cite{MPvH}.

Finally, we choose a smooth cutoff that vanishes on a neighborhood of
$[0,f(0)]$ and equals $1$ on $[f(i\sqrt\epsilon),f(i/2)]$. Then
$h(f(\sqrt{\Delta_X-1/4}))$ is finite rank and its $0$-trace equals its
ordinary trace. The parabolic term vanishes, and the coefficient of $1/g$
equals the contribution $h(f(i/2))$ of the constant eigenfunction.
In particular, we have the easy consequence of Markov's inequality: 
\begin{equation}
\label{eq:markov-intro}\begin{aligned}
&
\mathbb P_{\mathrm{WP}}^{g,n}\left(X:\lambda_1(X)<\frac{1}{4}-\epsilon\right)\\
\leq&\mathbb{P}_{\mathrm{WP}}^{g,n}\left(\zerotrace{\bigl(h(f(\sqrt{\Delta_X-1/4}))\bigr)}-h(f(i/2))\geq 1\right)\\
\leq& \mathbb{E}_{\mathrm{WP}}^{g,n}\left[\left|\zerotrace{\bigl(h(f(\sqrt{\Delta_X-1/4}))\bigr)}-h(f(i/2))\right|\right].
\end{aligned}
\end{equation}
For the specific choice of $h$ above, Lemma \ref{lem:first-correction-support}
gives $v_{0}(h)=0$ and $v_{1,n}(h)=h(f(i/2))=1$, and $C(h)$ will be of the order $\epsilon^{-m}$ for some $m>0$.
This bounds the expected number of eigenvalues in
$(0,1/4-\epsilon]$ by $C(n+1)^2/(g\epsilon^m)$ for a fixed $m$.
Taking $\epsilon=((1+n^2)/g)^\delta$ with $0<\delta<1/m$ gives Theorem \ref{thm:main}.

\subsection{Plan of the paper}
This paper is organized as follows.
Section \ref{sec:volumes} recalls the necessary background
on moduli spaces and collects the Weil--Petersson volume
estimates.
Section \ref{sec:trace formula} introduces the  $0$-trace and establishes its continuity.
In Section \ref{geo:section}, we derive the genus expansions
of averaged geodesic sums.
In Section \ref{sec:master}, we establish the polynomial and smooth master
inequalities and identify the support of the first two
coefficients.
The proof of Theorem \ref{thm:main} is completed in
Section \ref{sec:conclusion}.

\subsection{Notation}
Suppose that $f$ is a function on $\mathbb{R}$ and $I\subseteq \mathbb{R}$. We will write
    $$\|f\|_I = \sup_{x\in I}|f(x)|.$$
Throughout this paper, $C,c>0$ denote constants which may
increase from line to line.
Dependence on additional parameters is indicated by subscripts.

\subsection{Acknowledgments.}  Y.~Wu is partially supported by the National Key R \& D Program of China (2025YFA1017500) and NSFC grants No. 12361141813 and 12425107. Y.~He is supported by the ISF-NSFC joint research program (Grant No. 3109/23) and the European Research Council (ERC) under the European Union's Horizon 2020 research and innovation programme
(grant agreement No. 850956). J. Thomas has received funding from the Leverhulme Trust
through a Leverhulme Early Career Fellowship (Grant No. ECF-2024-440). H.~Zhang is supported by NSFC grant No. 12271007. W. Hide and J. Thomas are grateful for the visit to Tsinghua University in March 2026 where the ideas and details of this article were discussed and finalized. 

\subsection{AI declaration.} The authors alone developed all ideas and wrote the article. The authors take full responsibility for the entire content of the article. AI was used solely to assist with checking for typographical errors. 

We are aware of a recent AI-generated preprint (arXiv:2611.01477) that claims to provide a proof of \cite[Conjecture 4]{SW}. The presentation there is cumbersome and overly complicated since the result can be seen as an extension of existing works. As we had already worked out the details, we decided to continue writing this article so that this gap in the literature is not filled by a document only understandable to a computer.

\section{Weil--Petersson volume estimates}\label{sec:volumes}

\subsection{Moduli spaces and Mirzakhani's integration formula}
\label{sec:wp-background}

Let $S_{g,n}$ be a fixed oriented topological surface of
genus $g$ with $n$ labelled punctures, where $2g-2+n>0$.
A marked hyperbolic surface is a pair $(f,X)$, where $X$
is a complete finite-area hyperbolic surface with labelled cusps and
$f:S_{g,n}\to X$ is an orientation-preserving homeomorphism
respecting the labels.
The labelled punctures of $S_{g,n}$ correspond to the labelled cusps of $X$.
We say $f$ gives a marking on $X$ and it identifies curves on
 $S_{g,n}$ with curves on $X$.

The Teichm\"uller space $\mathcal T_{g,n}$ consists of
equivalence classes of marked hyperbolic surfaces.
Two pairs $(f,X)$ and $(f^\prime,X^\prime)$ are equivalent if there
is an orientation-preserving isometry $\varphi:X\to X'$
such that $\varphi$ is isotopic to $f^\prime\circ f^{-1}$ relative to the labelled punctures.
Let $\operatorname{Mod}_{g,n}$ denote the mapping class group which consists
of isotopy classes of orientation-preserving diffeomorphisms
of $S_{g,n}$ that fix each puncture.
There is a natural action of $\operatorname{Mod}_{g,n}$ on $\mathcal T_{g,n}$ through changing the marking, and
the moduli space is the resulting quotient
$$
\mathcal M_{g,n}
=\operatorname{Mod}_{g,n}\backslash\mathcal T_{g,n}.
$$
Equivalently, $\mathcal{M}_{g,n}$ is the collection of hyperbolic surfaces with genus $g$ and $n$ labelled cusps identified up to isometry.

The Weil--Petersson metric is the K\"ahler metric on $\mathcal{T}_{g,n}$ induced by
the $L^2$ pairing
$$
\langle\mu,\nu\rangle_{\mathrm{WP}}
=\int_X\mu\,\overline{\nu}\,\df A_X,
$$
where tangent vectors at $X$ are represented by harmonic
Beltrami differentials.
It is invariant under the mapping class group and therefore
descends to $\mathcal M_{g,n}$.

Let $\mathbb R_+=[0,\infty)$.
For $\mathbf x=(x_1,\ldots,x_n)\in\mathbb R_+^n$, 
analogously define $\mathcal T_{g,n}(\mathbf x)$ and
$\mathcal M_{g,n}(\mathbf x)$ to be the Teichm\"uller and moduli
spaces with labelled geodesic boundaries
of lengths $x_1,\ldots,x_n$, where a boundary of length zero
is treated as a cusp.

A pants decomposition consists of $3g-3+n$ pairwise disjoint simple
closed curves that cut $S_{g,n}$ into $2g-2+n$ pairs of pants.
Fixing such a decomposition, its geodesic representatives under a marking map give the
Fenchel--Nielsen coordinates
$(\ell_i,\tau_i)_{i=1}^{3g-3+n}$ on
$\mathcal T_{g,n}(\mathbf x)$, where $\ell_i>0$ is the length
of the $i$-th geodesic and $\tau_i\in\mathbb R$ is its
twist parameter.
Wolpert's formula \cite{WolpertFN} expresses the
Weil--Petersson symplectic form as
$$
\omega_{\mathrm{WP}}
=\sum_{i=1}^{3g-3+n}\df\ell_i\wedge \df\tau_i.
$$
The Weil--Petersson volume form is
$$
\df X=\frac{\omega_{\mathrm{WP}}^{3g-3+n}}{(3g-3+n)!},
$$
with  total finite  volume $V_{g,n}(\mathbf x)$.
Set 
$V_{g,n}=V_{g,n}(0^n)$. This induces a probability measure
$\df\mathbb P_{\mathrm{WP}}^{g,n}=V_{g,n}^{-1}\df X$.
We write $S_{g,p,b}$ for a surface of genus $g$ with $p$ cusps
and $b$ boundary components. Its corresponding volume is
$V_{g,p+b}(0^p,\mathbf x)$, where
$\mathbf x=(x_1,\ldots,x_b)$. 
Throughout, $|\mathbf x|$ denotes the sum of the entries
of $\mathbf x$.

Mirzakhani's integration formula expresses integrals of
sums over mapping class group orbits of a simple multicurve in terms of the volumes
of the surfaces obtained by cutting along it.
Let $\Gamma=(\gamma_1,\ldots,\gamma_m)$ be an ordered tuple
of pairwise disjoint, pairwise non-isotopic, oriented
essential non-peripheral simple closed curves on $S_{g,n}$.
Suppose that $S_{g,n}$ is cut into
$S_1\sqcup\ldots\sqcup S_r$ along $\Gamma$, where $S_i$ has genus $g_i$, $p_i$
original punctures, and $b_i$ new boundary components.
For $\mathbf x=(x_1,\ldots,x_m)$, let
$\mathbf x^{(i)}$ record the boundary lengths on $S_i$.
Each $x_j$ occurs twice among these vectors, once for each
side of the corresponding cutting curve. Mirzakhani's integration formula is given as follows.

\begin{theorem}[{\cite[Theorem 7.1]{MirInt}}]
    For every nonnegative measurable function
$F:(0,\infty)^m\to[0,\infty)$, 
$$
\begin{aligned}
&\int_{\mathcal M_{g,n}}
 \sum_{(\alpha_1,\ldots,\alpha_m)
       \in\operatorname{Mod}_{g,n}\cdot\Gamma}
 F(\ell_{\alpha_1}(X),\ldots,\ell_{\alpha_m}(X))\,\df X\\
&\qquad =
 c_\Gamma\int_{(0,\infty)^m}
 F(\mathbf x)
 \prod_{i=1}^r
 V_{g_i,p_i+b_i}(0^{p_i},\mathbf x^{(i)})
 \prod_{j=1}^m x_j\,\df \mathbf x.
\end{aligned}
$$
The sum runs over the orbit of the ordered oriented multicurve $\Gamma$. The constant $c_\Gamma\in(0,1]$ is explicit and depends on the mapping class group stabilizers of the curves and their gluing symmetries.
\end{theorem}

\subsection{Classical volume estimates}

Usage of the integration formula requires knowledge of the Weil--Petersson volumes of moduli spaces. We first record a non-exhaustive list of some estimates and expansions for the volumes that we will make use of throughout the article.

The following large genus asymptotic formula
was proven by Mirzakhani and Zograf when $n$ is fixed or grows slower than $\sqrt{g}$.

\begin{theorem}[{\cite[Theorems 1.2 and 1.8]{MZ}}]\label{vol:MZ}
There is a universal constant $B>0$ such that, for any $0\leq n=n(g) = o(\sqrt{g}),$
$$
 V_{g,n}
 =\frac{B}{\sqrt g}(2g-3+n)!(4\pi^2)^{2g-3+n}
 \left(1+O\left(\frac{1+n^2}{g}\right)\right)
$$
as $g\to\infty$.
\end{theorem}

Recent work of Liu and Xu \cite[Corollary 1.2]{LXWP} proves that $B=\pi^{-1/2}$, confirming a conjecture of Zograf when $n$ is fixed \cite{ZogConj}.

Mirzakhani also proved several useful comparisons between volumes.

\begin{lemma}[{\cite[Lemma 3.2, equations (3.8), (3.9) and (3.11)]{MirGrowth}}]\label{vol:adjacent}
There are absolute constants $c,C>0$ such that, for $2g-2+n\geq 1$,
$$
\begin{aligned}
c(2g-2+n)V_{g,n}
 &\leq V_{g,n+1}\leq C(2g-2+n)V_{g,n},\\
V_{g-1,n+2}&\leq C V_{g,n}, \quad g\geq1.
\end{aligned}
$$
Moreover, if $g\geq1$ and $n\geq2$, then $V_{g-1,n+2}\leq V_{g,n}$.
\end{lemma}

We will also make use of the following upper bound on Weil-Petersson volumes which is a minor modification of Gruschevsky \cite{Gru} and Schumacher-Trapani \cite{ST2001}.

\begin{lemma}[{\cite{Gru,ST2001} and \cite[Lemma 2.6]{HMT} for this form}]
\label{vol:GruST}
    There is a $C > 0$ such that for any $g, n$ with $2g + n \geq 3$,
    $$V_{g,n}\leq C^{2g+n}(2g+n)!.$$
\end{lemma}

\subsection{Uniform estimates and the required extensions}

The key inputs for obtaining the spectral gap result will be the existence of expansions for ratios of bordered Weil--Petersson volumes to those with only cusps whose error terms have explicit dependency on the depth of the expansion, boundary lengths and number of cusps and boundaries. We will also require that the expansions are valid for a large range of genus, cusp and boundary number.

Expansions similar to this already exist in the literature. For example, Mirzakhani and Zograf \cite{MZ} obtain expansions for fixed number of cusps/boundaries but with non-explicit errors in this number and the expansion depth. They also obtain first order expansions where the cusp/boundary dependency is explicit in the error. Anantharaman and Monk \cite{AM} also obtain similar expansions which provide more information about the coefficients of the expansion but no dependency on the number of cusps/boundaries or the expansion depth in the error. 

Upper and lower bounds for the volume ratios have also been obtained in for example \cite{MP,NWX,HWX}. A trivial upper bound that we record is 
    \begin{align}
    \label{vol:elementary}
        \frac{V_{g,n}(\mathbf{x})}{V_{g,n}}\leq \prod_{i=1}^n \frac{\sinh(x_i/2)}{x_i/2},
    \end{align}
holding for any suitable $g$ and $n$ with $\mathbf{x}\in\mathbb{R}^n_{\geq 0}$ (for any $x_i=0$, the right hand side factor is $1$).

The desired volume expansions that we require appear in \cite{HMT}. Although they are not explicitly stated in the form we write below, they follow immediately with minor modifications to the arguments therein which we outline.

\begin{theorem}[\cite{HMT}, Lemma 4.18]\label{vol:HMT-boundary}
There is an absolute constant $C>1$ such that, for all integers $n,k\geq 0$, $m\geq1$, there exist continuous functions $\{v_{j,n,m}(\mathbf{x})\}_{j\geq 1}$ on $\mathbb{R}^m_{+}$ for which the following expansion holds:
$$
\begin{aligned}
&\left|\frac{V_{g,n+m}(0^n,\mathbf x)}{V_{g,n+m}}
 -\prod_{i=1}^m\frac{\sinh(x_i/2)}{x_i/2}-\sum_{j=1}^k\frac{v_{j,n,m}(\mathbf x)}{g^j}\right|\\
 &\leq
 \frac{(C(k+1))^{C(k+1)}(n+m+k+1)^{k+1}m^{2(k+1)}(1+|\mathbf x|)^{2(k+1)}e^{|\mathbf x|/2}}{g^{k+1}},
\end{aligned}
$$
whenever
\begin{equation}\label{vol:HMT-boundary-range}
 g>(Ck)^C(n+m).
\end{equation}
For $j\geq1$, the coefficients satisfy
$$
 |v_{j,n,m}(\mathbf x)|
 \leq(Cj)^{Cj}(n+m+1)^jm^{2j}(1+|\mathbf x|)^{2j}e^{|\mathbf x|/2}.
$$
\end{theorem}

\begin{proof}[Proof sketch]
    We sketch the proof since the argument is essentially contained in \cite[Lemma 4.18]{HMT} with a little extra book-keeping. Therein, the desired result is proven up to less explicit exponents for the $(n+m+k+1)$ and $m$ terms in the error. Indeed, they show an exponent of the form $c(k+1)$ for $c>0$ non-explicit but universal.
    
    A careful reading of the proof shows that this non-explicit exponent enters only in the final lines where sub-optimal estimates are used. The desired error term that we seek follows by replacing the final bounds in the proof with the following estimate:
\begin{align*}
        &\sum_{\substack{t_1,\ldots,t_m\in\mathbb{Z}_{\geq 0} \\ \sum_{i=1}^m t_i \leq 2(k+1)}}\prod_{i=1}^m\frac{e^{\frac{x_i}{2}}}{2^{t_i}}(x_i+1)^{t_i} \\
        &\leq e^{|\mathbf{x}|/2}(|\mathbf{x}|+1)^{2(k+1)} \sum_{p=0}^{2(k+1)}{p+m-1 \choose m-1}\frac{1}{2^p}\\
        &\leq \sqrt{e}(m+2k+1)^{2(k+1)}e^{|\mathbf{x}|/2}(|\mathbf{x}|+1)^{2(k+1)}\\
        &\leq \sqrt{e}(2(k+1))^{2(k+1)}m^{2(k+1)}e^{|\mathbf{x}|/2}(|\mathbf{x}|+1)^{2(k+1)}.
        \end{align*}
    Note that since we set $n$ of the boundary lengths to be zero, they do not contribute in this part of the estimate compared with \cite[Lemma 4.18]{HMT}.  
\end{proof}

The following expansion is also obtained in \cite{HMT} which is a uniform and more explicit version of \cite[Theorem 4.1]{MZ}.

\begin{theorem}[{\cite[Theorem 4.2, $A3(k)$ and $A4(k)$]{HMT}}]\label{vol:HMT-adjacent}
There is an absolute constant $C>1$ such that, for all $n,k\geq0$, there exist coefficients $u_{j,n}$ and $w_{j,n}$ for $j\geq 1$ for which 
$$
\begin{aligned}
&\left|\frac{4\pi^2(2g-2+n)V_{g,n}}{V_{g,n+1}}
 -1-\sum_{j=1}^k\frac{u_{j,n}}{g^j}\right|+\left|\frac{V_{g-1,n+2}}{V_{g,n}}
 -1-\sum_{j=1}^k\frac{w_{j,n}}{g^j}\right| \\
 \leq&
 \frac{(C(k+1))^{C(k+1)}(n+k+2)^{k+1}}{g^{k+1}},
\end{aligned}
$$
whenever
\begin{equation}\label{vol:HMT-adjacent-range}
 g>(Ck)^C(n+1).
\end{equation}
Moreover, for any $j\geq1$,
$$
 |u_{j,n}|+|w_{j,n}|\leq(Cj)^{Cj}(n+j+1)^j.
$$
\end{theorem}

Using Theorems \ref{vol:HMT-boundary} and \ref{vol:HMT-adjacent} we obtain the following expansions comparing volume ratios with potentially differing Euler characteristics. These expansions appear as \cite[Corollary 4.1]{HMT} and are proved identically, except we take extra care to obtain the sharper exponents in the error term using the bound in Theorem \ref{vol:HMT-boundary}.

\begin{corollary}\label{geo:ratio}
There is an absolute constant $c>1$ such that the following expansions
hold. Let $0\leq g_1\leq g$, $0\leq p\leq n$, $b\geq1$, and $q\geq1$
be integers satisfying $2g_1-2+p+b>0$.
\begin{enumerate}
\item Suppose that
$$
 2g+n-q=2g_1+p+b,\qquad b\leq3q.
$$
Then there exist continuous functions
$R_{j,n}^{q,p,b}(\mathbf x)$, $j\geq q$, on $\mathbb R_+^b$ independent
of $g$ such that for any $k\geq q$,
$$
\begin{aligned}
&\left|\frac{V_{g_1,p+b}(0^p,\mathbf x)}{V_{g,n}}
       -\sum_{j=q}^{k}\frac{R_{j,n}^{q,p,b}(\mathbf x)}{g^j}\right|\\
\leq&
 \frac{1}{g^{k+1}}(c(k+1))^{c(k+1)}(p+b+k+2)^{k+1-q}b^{2(k+1)}(1+|\mathbf x|)^{2(k+1)}e^{|\mathbf x|/2},
\end{aligned}
$$
whenever $g>(ck)^cq(n+1)$.
\item Suppose that
    $$2g+n=2g_1+p+b,\qquad g-q\leq g_1\leq g.$$ 
    Then there exist continuous functions
$R_{j,n}^{0,p,b}(\mathbf x)$, $j\geq 1$, on $\mathbb R_+^b$ such that for any $k\geq1$,
$$
\begin{aligned}
&\left|\frac{V_{g_1,p+b}(0^p,\mathbf x)}{V_{g,n}}
       -\prod_{i=1}^b\frac{\sinh(x_i/2)}{x_i/2} -\sum_{j=1}^{k}\frac{R_{j,n}^{0,p,b}(\mathbf x)}{g^j}\right|\\
&\leq
 \frac{1}{g^{k+1}}(c(k+1))^{c(k+1)}(p+b+k+2)^{k+1}b^{2(k+1)}
(1+|\mathbf x|)^{2(k+1)}e^{|\mathbf x|/2},
\end{aligned}
$$
whenever $g>(ck)^cq(n+1)$. We set $$
R_{0,n}^{0,p,b}(\mathbf x)=\prod_{i=1}^b \frac{\sinh  (x_i/2)}{x_i/2}.
$$
\end{enumerate}
\end{corollary}

\begin{proof}[Proof sketch]
The two expansions follow the argument of
\cite[Corollary 4.1]{HMT}.
For (1), let $\ell=\lfloor(p+b)/2\rfloor$.
If $\ell\geq1$ and $g>g_1$, choose integers $r_1\geq0$ and
$1\leq r_2\leq\ell$ such that
$ g=g_1+r_1\ell+r_2.$
Otherwise, set $r_1=0$ and $r_2=g-g_1$.
Write
$
 B=p+b-2\ell\min\{r_1,1\}.
$
We use the decomposition
$$
\begin{aligned}
\frac{V_{g_1,p+b}(0^p,\mathbf x)}{V_{g,n}}
&=
\frac{V_{g_1,p+b}(0^p,\mathbf x)}{V_{g_1,p+b}}
\times
\prod_{s=0}^{r_1-1}\prod_{j=0}^{\ell-1}
\frac{V_{g_1+s\ell+j,p+b-2j}}
     {V_{g_1+s\ell+j+1,p+b-2(j+1)}}\\
&\times
\prod_{j=0}^{r_2-1}
\frac{V_{g_1+r_1\ell+j,n+2r_2-2j}}
     {V_{g_1+r_1\ell+j+1,n+2r_2-2(j+1)}}\\
&\times
\prod_{s=1}^{r_1-1}\prod_{j=0}^{2\ell-1}
\frac{
 V_{g_1+s\ell,p+b-2\ell+j}
 \bigl(4\pi^2(2g_1+p+b+2\ell(s-1)+j-2)\bigr)}
 {V_{g_1+s\ell,p+b-2\ell+j+1}}\\
&\times
\prod_{j=0}^{n+2r_2-B-1}
\frac{
 V_{g_1+r_1\ell,B+j}
 \bigl(4\pi^2(2g_1+2r_1\ell+B+j-2)\bigr)}
 {V_{g_1+r_1\ell,B+j+1}}\\
&\times
\prod_{j=0}^{q-1}
\frac{1}{4\pi^2(2g_1+p+b+j-2)}.
\end{aligned}
$$
The expansion then follows from repeated application of
Theorems \ref{vol:HMT-boundary} and \ref{vol:HMT-adjacent},
as in the proof of \cite[Corollary 4.1]{HMT}.
There are $g-g_1\leq2q\leq2k$ genus-changing ratios and
$q$ cusp-changing ratios, and all intermediate cusp indices
are at most $p+b+q\leq p+b+k$.
Collecting terms of total relative order $s$ gives at most
the power $(p+b+k+2)^s$; the number of terms and the genus
shifts are absorbed into the factor $(c(k+1))^{c(k+1)}$.

The saving of $q$ in the exponent of $p+b+k+2$ arises from
the final product starting at order $g^{-q}$, so that only
relative orders up to $k-q$ are needed. More generally,
$$
\begin{aligned}
&\left|
 \prod_{j=0}^{q-1}
 \frac{1}{4\pi^2(2g_1+p+b+j-2)}
 -
 \frac{1}{(8\pi^2g_1)^q}
 \sum_{s=0}^k\frac{\theta_{p,b,s}}{g_1^s}
 \right|\\
&\qquad\leq
 \frac{(2(k+1))^{2(k+1)}(p+b+k+2)^{k+1}}
      {g^{q+k+1}},
\end{aligned}
$$
where
$$
\theta_{p,b,s}
=
\frac{(-1)^s}{2^s}
\sum_{\substack{
 k_0,\ldots,k_{q-1}\geq0\\
 k_0+\cdots+k_{q-1}=s}}
\prod_{j=0}^{q-1}(p+b+j-2)^{k_j}.
$$
The second part follows similarly.
\end{proof}

We will also need explicit bounds on certain summations of products of Weil--Petersson volumes. These arise naturally in the consideration of integrating over lengths of non-simple closed geodesics.

Let $\gamma$ be a nonsimple closed geodesic on a hyperbolic surface $X$.
Take a regular neighbourhood $N(\gamma,\epsilon)$ and fill in the disk components
of its complement, replace peripheral boundary curves by cusps, and
tighten the remaining boundary curves to geodesics.
This gives the hyperbolic surface $Y$ filled by $\gamma$. That is, the complement
of $\gamma$ in $Y$ consists of disks, punctured disks, and annuli
adjacent to geodesic boundary components.

The interior of $Y$ is embedded in $X$, but two distinct boundary components
of $Y$ may have the same geodesic image in $X$.
These components are counted as distinct boundary copies, and each
pair with the same image is regarded as being joined by an annulus.

In Section \ref{geo:section}, the non-simple closed geodesics that we will wish to control carefully will be those whose filled subsurface has small Euler characteristic and in the complement there is a connected component $W$ with large Euler characteristic:
    $$|\chi(W)|=2g+n-2-q,$$
for some $q\leq k$ where $k$ is the order of an expansion we desire. The volume of the moduli space corresponding to the topological configuration of $W$ will then have an expansion given by Corollary \ref{geo:ratio}. 

The geodesics for which no such component $W$ exists will be subdominant to leading order computation and a bound on their contribution will suffice. In this case, we will be in the following setup:

Fix a connected surface (this will be $Y$) of genus $g_0$ with
$p$ cusps and $b\geq1$ labelled boundary components. Put
$s=2g_0-2+p+b$. We will have either $s\geq1$ or the cylinder $(g_0,p,b)=(0,0,2)$ with $s=0$ (this lets us include the case of a simple closed geodesic).  

A complementary configuration consists of a
partition of $\{1,\ldots,b\}$ into non-empty subsets
$I_1,\ldots,I_r$, ordered by their least elements, and integers
$g_i,p_i\geq0$, $b_i:=|I_i|$ for $1\leq i\leq r$. 

For each $i$, $2g_i-2+p_i+b_i\geq1$ corresponds to a subsurface of type $S_{g_i,p_i,b_i}$, while $(g_i,p_i,b_i)=(0,0,2)$ represents an annular pairing of two boundary components of the fixed surface.
To be admissible, we require the following basic topological conditions
\begin{equation}\label{geo:admissible}
\begin{aligned}
& \sum_{i=1}^r p_i=n-p,\quad
\sum_{i=1}^r b_i=b,
 \\
 &\sum_{i=1}^r(2g_i-2+p_i+b_i)=2g-2+n-s.
\end{aligned}
\end{equation}
These conditions are exactly the Euler characteristic and cusp conditions so that the complementary subsurfaces glue back
to a connected surface of signature $(g,n)$.

\begin{lemma}\label{geo:tail}
There is an absolute constant $C>1$ such that the following holds.  Let $k\geq0$,
$k+1\leq\sqrt g$, and
$$
 g\geq C(n+1)(k+g_0+p+b+1)^C.
$$

Then
$$
\begin{aligned}
&\frac{1}{V_{g,n}}
 \sum\frac{n!}{p!\,p_1!\cdots p_r!}
       \prod_{i:2g_i+p_i+b_i-2\geq1}V_{g_i,p_i+b_i}\\
\leq&
 \frac{(n+1)^{k+2}(C(k+1))^{C(k+1)}(C(g_0+p+b+1))^{C(g_0+p+b+1)}}{g^{k+1}},
\end{aligned}
$$
where the sum is over all the complementary configurations satisfying \eqref{geo:admissible} and
$$
 \max_i(2g_i-2+p_i+b_i)\leq 2g-2+n-k-1.
$$\end{lemma}
Note that the sum also takes into account the
partitions of the labelled boundary components. The cylinder case accounts for the complementary configurations of a simple closed geodesic.

\begin{proof}[Proof of Lemma \ref{geo:tail}]
Let $\chi=2g-2+n$ for $S_{g,n}$ and $\chi_i=2g_i-2+p_i+b_i$ for the $i$-th
complementary component. Then
$$
 s+\sum_{i=1}^r \chi_i=\chi.
$$
An annular pairing has $\chi_i=p_i=0$ and volume factor $1$.
Choose an index $*$ such that $\chi_*=\max_i\chi_i$ and set
$d=\chi-\chi_*\geq k+1$ by hypothesis.
We use $K$ for absolute constants in the proof which can change from line to line.

Set $A=4\pi^2$. If
$2i-2+j\geq1$ and $j\geq1$, then
\begin{equation}\label{app:tail-volume-upper}
 V_{i,j}\leq K A^{2i-3+j}(2i-3+j)!.
\end{equation}
Indeed, for $j\geq4$, Lemma \ref{vol:adjacent} gives
$V_{i,j}\leq V_{i+1,j-2}$. Iterating reduces the assertion to
$j=1,2,3$, where it follows from Theorem \ref{vol:MZ} after increasing
$K$.

\smallskip
\noindent\emph{The case $k+1\leq d\leq\delta g$.}
Here $\delta\in(0,1/4)$ is an absolute constant to be chosen below.
For sufficiently large $g$, we have $\chi_*=\chi-d\geq g$.
Lemma \ref{vol:adjacent} then gives
$$
 \frac{V_{g_*,p_*+b_*+j}}{V_{g_*,p_*+b_*+j+1}}
 \leq\frac{K}{\chi_*+j}\leq\frac{K}{g},
 \qquad 0\leq j<d.
$$
Since $p_*+b_*+d=n+2(g-g_*)$ and
$g=g_0+\sum_i g_i+b-r\geq g_*$, the same lemma gives
$$
 V_{g_*,p_*+b_*+d}
 =V_{g_*,n+2(g-g_*)}\leq K V_{g,n}.
$$
Multiplying the $d$ ratios above and using this comparison gives
\begin{equation}\label{app:tail-largest}
 \frac{V_{g_*,p_*+b_*}}{V_{g,n}}\leq K\left(\frac K g\right)^d.
\end{equation}

Let $P=n-p_*=p+\sum_{i\ne *}p_i$. Since
$\sum_{i\ne *}\chi_i=d-s\leq d$, \eqref{app:tail-volume-upper}
bounds the product of the remaining volume factors by
$K^d\prod_{i\ne *}\chi_i!$. The cusp-label factor satisfies
$$
 \frac{n!}{p!\prod_i p_i!}
 \leq \frac{(n+1)^P}{\prod_{i\ne *}p_i!}.
$$
To bound $\prod_{i\ne *}{\chi_i!}/{p_i!}$, let $u_+=\max(u,0)$ and note that
$p_i-\chi_i=2-2g_i-b_i$ is positive precisely when $g_i=0$ and
$b_i=1$, in which case it equals $1$. Hence
\begin{equation}\label{app:tail-labels}
\begin{aligned}
 P+\sum_{i\ne *}(\chi_i-p_i)_+
 &=p+\sum_{i\ne *}\chi_i+\#\{i\ne *:g_i=0,\ b_i=1\}\\
 &\leq p+d-s+b-1=d+1-2g_0\leq d+1.
\end{aligned}
\end{equation}
Here we use that at most $b-1$ boundary labels belong to components other than
the largest one. Since $\chi_i!/p_i!\leq(d+1)^{(\chi_i-p_i)_+}$ for
$i\ne *$, \eqref{app:tail-largest} and \eqref{app:tail-labels}
bound each labelled summand by
$$
 \left(\frac K g\right)^d(n+d+1)^{d+1}.
$$

There are at most $b^b$ boundary partitions and at most $b$ choices
of the distinguished block. For fixed partition, distinguished block,
and $d$, the remaining $\chi_i$ have sum at most $d$ and the remaining
$p_i$ have sum at most $d+1$.
So, the number of their choices is at most
$\binom{d+b}{b}\binom{d+1+b}{b}\leq 2^{2d+2b+1}$.
These choices determine $\chi_*,p_*$ and then every $g_i$. Thus the total
contribution for a given $d$ is at most
$$
 (Kb)^{Kb}\frac{K^d(n+d+1)^{d+1}}{g^d}.
$$
The ratio of this contribution bound at $d+1$ and $d$ is bounded by
$eK(n+d+2)/g$. So, choosing $\delta$ sufficiently small and the
constant $C$ in the hypothesis sufficiently large, this
ratio is at most $1/2$ for $d\leq\delta g$. Summing from $d=k+1$ thus gives
\begin{equation}\label{app:tail-near}
 (Kb)^{Kb}(K(k+1))^{K(k+1)}
 \frac{(n+1)^{k+2}}{g^{k+1}}
\end{equation}
as an upper bound for the sum.

\smallskip
\noindent\emph{The case $d>\delta g$.}
Theorem \ref{vol:MZ} at $n=0$ gives
$$
 \frac{V_{g,0}}{A^{2g-3}(2g-3)!}\geq \frac{1}{K\sqrt g}.
$$
So by Lemma \ref{vol:adjacent} we have
$$
\begin{aligned}
 \frac{V_{g,n}}{A^{\chi-1}(\chi-1)!}
 &=
 \frac{V_{g,0}}{A^{2g-3}(2g-3)!}
 \prod_{j=0}^{n-1}\frac{V_{g,j+1}}{A(2g-2+j)V_{g,j}}\\
 &\geq \frac{K^{-(n+1)}}{\sqrt g}.
\end{aligned}
$$Together with \eqref{app:tail-volume-upper},
this gives
$$
 \frac{\prod_{i:\chi_i\geq1}V_{g_i,p_i+b_i}}{V_{g,n}}
 \leq K^{n+b+1}\chi\sqrt g\,\frac{s!\prod_i \chi_i!}{\chi!}.
$$
Every part in the list $s,\chi_1,\ldots,\chi_r$ is at most $\chi-\delta g$.
 The list can be divided
into two groups whose sums are both at least $\delta g/2$. If a part is at least $\delta g/2$, take that part as one group.
Otherwise add parts until their sum first reaches $\delta g/2$.
Calling the smaller group sum $j$, we obtain
$$
 \frac{s!\prod_i \chi_i!}{\chi!}
 \leq \binom{\chi}{j}^{-1}\leq 2^{-j}\leq 2^{-\delta g/2},
$$
where we used $\delta g/2\leq j\leq \chi/2$.

The cusp-label factor is at most $(b+1)^n$, since each label is
assigned to the fixed surface or to one of the $r\leq b$ complementary
components. For each of the at most $b^b$ boundary partitions there
are at most $(\chi+1)^{2b}$ choices of the integers $g_i,p_i$.
Since $\chi\leq3g$, the total sum in this case is bounded by
$$
 \exp\left(-\frac{\delta\log 2}{2}g
       +K(n+1)\log(b+2)+K(b+1)\log(g+1)\right).
$$
Since $g\geq C(n+1)(b+1)^C$, then for large $C$, the two positive term can be bounded by $(\delta \log 2)g/4$.
The resulting bound $2^{-\delta g/4}$ is at most
$g^{-(k+1)}$, since $k+1\leq\sqrt g$ and $g$ is sufficiently large.
Combining this with \eqref{app:tail-near} and using
$b\leq g_0+p+b+1$ proves the lemma.
\end{proof}


The following observation shows that, after summing over cusp labels,
the error bounds in Corollary \ref{geo:ratio} satisfy the same order in $n$
as in Lemma \ref{geo:tail}.

\begin{lemma}\label{geo:cusp-budget}
Suppose $2g-2+n>2k$. If a complementary configuration of a connected
filled subsurface (or a cylinder) has a component $W$ with 
$d=2g-2+n-|\chi(W)|\leq k$, then $W$ is the unique such component.
The number $P$ of cusps outside $W$ and the number $B$ of its boundary
copies satisfy
$$
 P\leq d+1,\qquad B\leq d+2.
$$
\end{lemma}

\begin{proof}
Two such components would have total complexity greater than
$2g-2+n$, hence uniqueness.
Gluing the original surface to all complementary components other than
$W$, including other possible cylinders, gives a connected surface
$Z$ with $B\geq1$ boundaries. Then
both inequalities follow from $|\chi(Z)|=d=2g(Z)-2+P+B$ and $B\geq 1$.
\end{proof}

For a fixed topological configuration, the number of cusp labellings is
at most
$$
 \frac{n!}{(n-P)!}\leq(n+1)^P\leq(n+1)^{d+1}.
$$
If $1\leq d\leq k$, apply the first part of Corollary \ref{geo:ratio}
to $W$ with $(p,b,q)=(n-P,B,d)$. Its boundary condition holds since
$B\leq d+2\leq3d$, and its range holds whenever
$g\geq C(n+1)(k+1)^C$. Moreover,
$$
 B^{2(k+1)}\leq(3k)^{2(k+1)},\qquad
 n-P+B+k+2\leq4(n+k+1).
$$
The factors depending only on $k$ are absorbed into
$(C(k+1))^{C(k+1)}$. After multiplication by the cusp-label factor,
the dependence of the remainder on $n$ and $g$ is bounded by
\begin{equation}\label{geo:power-bookkeeping}
\begin{aligned}
 &(n+1)^{d+1}(n+k+1)^{k+1-d}g^{-k-1}\\
 &\qquad\leq(k+1)^{k+1}(n+1)^{k+2}g^{-k-1}.
\end{aligned}
\end{equation}
If $d=0$, the original surface is a cylinder and there are no other
stable complementary components, so $P=0$ and $B=2$. For $k\geq1$,
the second part of Corollary \ref{geo:ratio}, with $q=1$, gives the same
bound, since no cusp-label factor is needed.
Thus the labelled remainder from Corollary \ref{geo:ratio} has at most the
power $(n+1)^{k+2}$ in $n$, which matches the order in Lemma \ref{geo:tail}.

\section{Selberg's Trace formula}\label{sec:trace formula}

Throughout this section, let $X\in\mathcal M_{g,n}$ with $g\geq1$.
We will use the normalized Fourier transform
$$
\widehat f(u)=\frac1{2\pi}\int_{\mathbb R}f(r)e^{-iru}\,\df r,
\qquad
f(r)=\int_{\mathbb R}\widehat f(u)e^{iru}\,\df u.
$$

The main tool we will use to understand the spectral gap will be the selection of an appropriate test in the Selberg trace formula. We recall this formula next.

\begin{theorem}[{\cite[Theorem 10.2]{Iwaniec}}]
    Let $X\in\mathcal{M}_{g,n}$ and let
        $$0=\lambda_0 <\lambda_1\leq\lambda_2\leq \ldots$$
    denote the discrete spectrum of $\Delta_X$. For $j\geq 0$ set
        $$r_j = \begin{cases}
            \sqrt{\lambda_j-\frac{1}{4}} & \text{if $\lambda_j>\frac{1}{4}$,} \\
            i\sqrt{\frac{1}{4}-\lambda_j} & \text{if $\lambda_j\leq\frac{1}{4}$.}
        \end{cases}$$
    Then for any smooth test function $f$ with even Fourier transform $\hat{f}\in C_c^\infty (\mathbb{R})$, 
        \begin{equation}\label{eq:corrected-selberg}
\begin{aligned}
&\sum_j f(r_j)+\frac1{4\pi}\int_{\mathbb R}f(r)
 \left(-\frac{\phi_X'}{\phi_X}\right)(1/2+ir)\,\df r\\
=&\frac{\operatorname{area}(X)}{4\pi}
 \int_{\mathbb R}f(r)r\tanh(\pi r)\,\df r
+\sum_{\gamma\in\mathcal P(X)}\sum_{m\geq1}
 \frac{\ell_\gamma\widehat f(m\ell_\gamma)}{2\sinh(m\ell_\gamma/2)}
\\
&+\frac{f(0)}4\operatorname{Tr}(I-\Phi_X(1/2))\\
&-n\widehat f(0)\log 2-\frac n{2\pi}
 \int_{\mathbb R}f(r)\operatorname{Re}\psi(1+ir)\,\df r,
\end{aligned}\end{equation} 
where
    \begin{enumerate}
        \item $\mathcal{P}(X)$ is the collection of primitive (not a proper iterate) oriented closed geodesics on $X$,
        \item $\ell_\gamma$ is the length of $\gamma$,
        \item $\Phi_X(s)$ is the $n\times n$ scattering matrix at parameter $s$,
        \item $\phi_X(s)$ is the determinant of $\Phi_X(s)$,
        \item $\psi(s)=\Gamma'(s)/\Gamma(s)$ is the digamma function.
    \end{enumerate}
\end{theorem}


Note that when $n=0$, all scattering and cusp terms below are absent and we recover the usual Selberg trace formula for closed surfaces.

The integral involving
$-\phi_X'/\phi_X$ is the regularized contribution of the continuous
spectrum. Here we use the fact that $\psi(1-ir)=\overline{\psi(1+ir)}$.

\subsection{Choice of test function.}

We use a basic test function considered in \cite[Section 2.2]{MNP}. Let $\eta$ be an even, smooth, non-negative function supported on $[-1/2,1/2]$ and positive on $(-1/2,1/2)$. Set $\hat{f} = \eta * \eta$. Then $f$ has the following properties:

\begin{equation}\label{eq:f-properties}
\begin{aligned}
&0\leq f(r)\leq f(0) \text{ for }r\in\mathbb R,\\
&t\longmapsto f(it)\text{ is strictly increasing for }t>0.
\end{aligned}
\end{equation}
These are easily checkable: the fact that $f\geq0$ follows from the convolution theorem, the upper
bound follows from $\widehat f\geq0$. The monotonicity follows from
$$
f(it)=2\int_0^1\widehat f(u)\cosh(tu)\,\df u.
$$
As a result, we have
$$
\operatorname{Spec}\bigl(f(\sqrt{\Delta_X-1/4})\bigr)
\subset[0,f(i/2)],
$$
where the spectral multiplier at $0\leq\lambda<1/4$ is understood as
$f(i\sqrt{1/4-\lambda})$.

\subsection{Basic estimates in the trace formula}

The role of $f$ is to obtain a bounded operator $f(\sqrt{\Delta_X-1/4})$ that allows us to distinguish between the eigenvalues above and below $\frac{1}{4}$. Our goal will be to consider $h(f(\sqrt{\Delta_X-\frac{1}{4}}))$ for some smooth function $h$ that localises on the image of the eigenvalues below $\frac{1}{4}-\varepsilon$. 

We consider functions of the form $h(x)=x\widetilde h(x)$ with
$\widetilde h\in C([0,f(i/2)])$. This will ensure that the normalized discrete spectral sum
\begin{equation}\label{eq:discrete-trace}
\frac1g\sum_{\lambda_j\text{ discrete}}h(f(r_j))
\end{equation}
is absolutely convergent. Indeed, this follows from the rapid decay of $f$ and the Weyl upper bound for the discrete spectrum \cite[Section 11.1]{Iwaniec}.

For smooth $\widetilde h$, let $K(z,w)$ be the kernel of
$h(f(\sqrt{\Delta_X-1/4}))$, and let $X_{\leq Y}$ be obtained by
truncating every cusp at the horocycle of length $Y^{-1}$. The
$0$-trace is the finite part
$$
\zerotrace\bigl(h(f(\sqrt{\Delta_X-1/4}))\bigr)
=\lim_{Y\to\infty}\left[
\int_{X_{\leq Y}} K(z,z)\,\dvol_X(z)
-n\widehat{h\circ f}(0)\log Y\right].
$$
For any closed $X$, the diagonal integral is the ordinary trace. If the
operator has finite rank on a cusped surface, then its continuous
multiplier vanishes, and then the logarithmic term is zero and the
diagonal integral converges to the ordinary trace.

The way to access $h\circ f$ will be through approximation of $h$ by polynomials. In this case, the trace formula takes a particularly nice form. Indeed, if $\widetilde h(x)$ is a polynomial, then by the convolution theorem, the Fourier transform $\widehat{h\circ f}$ is a finite linear combination of $(\widehat f)^{*j}$ with $j\geq1$, so it is smooth
and compactly supported.

In this case, the geometric expression for the $0$-trace is
\begin{equation}\label{eq:corrected-geometric-definition}
\begin{aligned}
 \zerotrace\bigl(h(f(\sqrt{\Delta_X-1/4}))\bigr)
=&\frac{\operatorname{area}(X)}{4\pi}
  \int_{\mathbb R}h(f(r))r\tanh(\pi r)\,\df r\\
 +&\sum_{\gamma\in\mathcal P(X)}\sum_{m\geq1}
 \frac{\ell_\gamma \widehat{h\circ f}(m\ell_\gamma)}{2\sinh(m\ell_\gamma/2)}
+p_n(h),
\end{aligned}
\end{equation}
where $p_n(h)$ is the parabolic term given in \eqref{eq:parabolic-term}.
Indeed, for smooth $\widetilde h$ the Maass--Selberg relations
\cite[Section 10.2]{Iwaniec} give
\begin{equation}\label{eq:corrected-spectral-definition}
\begin{aligned}
&\zerotrace\bigl(h(f(\sqrt{\Delta_X-1/4}))\bigr)\\
=&\sum_jh(f(r_j))+\frac1{4\pi}\int_{\mathbb R}h(f(r))
 \left(-\frac{\phi_X'}{\phi_X}\right)(1/2+ir)\,\df r\\
+&\frac{h(f(0))}4\operatorname{Tr}\Phi_X(1/2).
\end{aligned}
\end{equation}
The bound $|h(f(r))|\leq \|\widetilde h\|_{[0,f(i/2)]}f(r)$
controls the spectral integrals and the cusp terms by those for $f$.
In the oscillatory term, subtracting the amplitudes at $r=0$ with a
smooth even cutoff leaves integrable remainders after division by
$r$. The Riemann--Lebesgue lemma and the Dirichlet integral then give
the last term in \eqref{eq:corrected-spectral-definition}. Comparing
with \eqref{eq:corrected-selberg} gives \eqref{eq:corrected-geometric-definition}.

The next lemma supplies the
continuity needed to pass from polynomials to smooth functions.

\begin{lemma}\label{lem:corrected-continuity}
There is a constant $C_f>0$,
independent of $g,n$ and $X$, such that, for any polynomial $\widetilde h$,
$$
|\zerotrace\bigl(h(f(\sqrt{\Delta_X-1/4}))\bigr)|
 \leq \|\widetilde h\|_{[0,f(i/2)]}
 \left(\zerotrace\bigl(f(\sqrt{\Delta_X-1/4})\bigr)+C_f(g+n)\right).
$$
So, for each $X\in\mathcal M_{g,n}$, the $0$-trace extends
continuously from polynomials to $C([0,f(i/2)])$. 
\end{lemma}

\begin{proof}
For $n=0$ the bound follows from the spectral sum and $f\geq0$.
Suppose $n\geq1$.
Following the treatment of the scattering term in
Hide and Thomas \cite[Section 5]{HT}, we separate its positive
and negative parts. By \cite[(11.9)]{Iwaniec},
$$
 \left(-\frac{\phi_X'}{\phi_X}\right)(1/2+ir)
 =2\log b_1+S_+(r)+S_-(r),
$$
where $b_1$ is the first Dirichlet series parameter in
\cite[(3.6)]{HT}, and $b_1\geq1$ by \cite[Lemma 3.3]{HT}. Here,
$$
S_+(r)=\sum_{\substack{\beta+i\sigma\text{ a pole of }\phi_X\\
                       \beta<1/2}}
 \frac{1-2\beta}{(1/2-\beta)^2+(r-\sigma)^2}\geq0,$$
$$S_-(r)=\sum_{\substack{\beta\text{ a pole of }\phi_X\\
                       1/2<\beta\leq1}}
 \frac{1-2\beta}{r^2+(1/2-\beta)^2}\leq0.
$$
Poles are also counted with multiplicities. A pole
$\beta\in(1/2,1]$ contributes to a corresponding discrete eigenvalue
$\beta(1-\beta)<1/4$. So their total multiplicity, $N_X$, is at most the total number of small eigenvalues which by Otal and Rosas \cite{OR} satisfies $N_X\leq2g+n-2$. For each pole $\beta\in(1/2,1]$,
$$
 \int_{\mathbb R}
 \frac{2\beta-1}{r^2+(\beta-1/2)^2}\,\df r=2\pi.
$$
It follows that
\begin{equation}
 \frac1{4\pi}\int_{\mathbb R}f(r)(-S_-(r))\,\df r
 \leq\frac{f(0)}2N_X\leq C_f(g+n).
\label{eq:negative-scattering-mass}
\end{equation}
Let $C_X(\widetilde h)$ denote the last term of \eqref{eq:corrected-spectral-definition}. Since the eigenvalues of
$\Phi_X(1/2)$ belong to $\{-1,1\}$, we have
$$
|\operatorname{Tr}\Phi_X(1/2)|\leq n.
$$
This gives
\begin{equation}
 |C_X(\widetilde h)|\leq C_fn\|\widetilde h\|_{[0,f(i/2)]}.
\label{eq:cusp-correction-bound}
\end{equation}
Let $Q_X^+$ and $Q_X^-$ be the positive
functionals
$$
\begin{aligned}
Q_X^+(\widetilde h)
&=\sum_jf(r_j)\widetilde h(f(r_j))
 +\frac1{4\pi}\int_{\mathbb R}
 f(r)\widetilde h(f(r))(2\log b_1+S_+(r))\,\df r,\\
Q_X^-(\widetilde h)
&=\frac1{4\pi}\int_{\mathbb R}
 f(r)\widetilde h(f(r))(-S_-(r))\,\df r.
\end{aligned}
$$
The trace formula for $f$, together with
\eqref{eq:negative-scattering-mass}, shows that $Q_X^+(1)$ is finite.
The identity
$$
 \zerotrace\bigl(h(f(\sqrt{\Delta_X-1/4}))\bigr)
 =Q_X^+(\widetilde h)-Q_X^-(\widetilde h)+C_X(\widetilde h)
$$
now defines the desired continuous extension to
$\widetilde h\in C[0,f(i/2)]$. Taking $\widetilde h=1$
and using the above bounds, we have
$$\begin{aligned}
 Q_X^+(1)
 =&\zerotrace\bigl(f(\sqrt{\Delta_X-1/4})\bigr)+Q_X^-(1)-C_X(1)\\
 \leq &\zerotrace\bigl(f(\sqrt{\Delta_X-1/4})\bigr)+C_f(g+n),
 \end{aligned}
$$
and then we have
$$
\begin{aligned}
|\zerotrace\bigl(h(f(\sqrt{\Delta_X-1/4}))\bigr)|
 &\leq\|\widetilde h\|_{[0,f(i/2)]}
 \bigl(Q_X^+(1)+Q_X^-(1)+C_fn\bigr)\\
 &\leq\|\widetilde h\|_{[0,f(i/2)]}
 \bigl(\zerotrace\bigl(f(\sqrt{\Delta_X-1/4})\bigr)+C_f(g+n)\bigr)   
\end{aligned} 
$$
as desired.
\end{proof}

For continuous $\widetilde h$, we use the right-hand side of
\eqref{eq:corrected-spectral-definition} to define the $0$-trace. The parabolic term is
\begin{equation}\label{eq:parabolic-term}
p_n(h)=\frac n4 h(f(0))-\frac{n}{2\pi}
\int_{\mathbb R}h(f(r))\bigl(\log2+\operatorname{Re}\psi(1+ir)\bigr)\,\df r.
\end{equation}
Since $|h(f(r))|\leq f(r)\|\widetilde h\|_{[0,f(i/2)]}$ and
$|\operatorname{Re}\psi(1+ir)|\leq C+\log(1+r^2)$, the rapid decay of $f$
gives $|p_n(h)|\leq C_fn\|\widetilde h\|_{[0,f(i/2)]}$.
Then for any polynomial $\widetilde h$, taking expectations in
\eqref{eq:corrected-geometric-definition} gives
\begin{equation}\label{eq:T-geometric}
\begin{aligned}
&\avgzerotrace{h(f(\sqrt{\Delta_X-1/4}))}\\
=&\left(1+\frac{n/2-1}{g}\right)
\int_{\mathbb R}h(f(r))r\tanh(\pi r)\,\df r\\
&+\frac1g\mathbb E_{\mathrm{WP}}^{g,n}\left[
\sum_{\gamma\in\mathcal P(X)}\sum_{m\geq1}
\frac{\ell_\gamma \widehat{h\circ f}(m\ell_\gamma)}{2\sinh(m\ell_\gamma/2)}\right]+\frac{p_n(h)}g.
\end{aligned}
\end{equation}
Taking expectations in \eqref{eq:corrected-spectral-definition}, with the normalization in \eqref{eq:discrete-trace}, gives
\begin{equation}\label{eq:v2-def}\begin{aligned}
&\avgzerotrace{h(f(\sqrt{\Delta_X-1/4}))}\\=&\frac1g\mathbb E_{\mathrm{WP}}^{g,n}\left[
\sum_{j\geq 0}h(f(r_j))\right]-v_2(h;g,n),
\end{aligned}
\end{equation}
where
\begin{equation}\label{eq:v2-formula}
\begin{aligned}
v_2(h;g,n)={}&
-\frac{h(f(0))}{4g}\mathbb E_{\mathrm{WP}}^{g,n}\left[
\operatorname{Tr}\Phi_X(1/2)\right]\\
&-\frac1{4\pi g}\mathbb E_{\mathrm{WP}}^{g,n}\left[
\int_{\mathbb R}h(f(r))
\left(-\frac{\phi_X'}{\phi_X}\right)(1/2+ir)\,\df r\right].
\end{aligned}
\end{equation}
Lemma \ref{lem:corrected-continuity} and Corollary \ref{cor:uniform-bound}
ensure that the expectations in \eqref{eq:v2-def} and \eqref{eq:v2-formula}
are finite for continuous $\widetilde h$ when $g\geq C_0(n+1)$.

\section{Genus expansions of averaged geodesic sums}\label{geo:section}

The core quantity that we need to understand will be the expectation of the sum over primitive geodesics appearing in \eqref{eq:corrected-geometric-definition}. To this end, we will derive expansions in powers of $1/g$ for Weil--Petersson
averages of weighted geodesic sums. Using Lemma \ref{geo:cusp-budget}
to control the cusp labels, we treat simple and non-simple geodesics
separately.

\subsection{The contribution of simple geodesics}

Let $\mathcal P^{\mathrm{simp}}(X)\subset\mathcal P(X)$ be the set of
primitive, oriented, simple geodesics.  For $L\geq1$, let $U$ be a continuous function on $(0,\infty)$
vanishing for $\ell>L$, and assume that
$\ell U(\ell)$ has a finite limit as $\ell$ tends to $0$.

\begin{proposition}\label{geo:simple}
There are functions
$b_{j,n}^{\mathrm{simp}}(U)$, linear in $U$ and independent of $g$, such
that for any $k\geq1$ and
$g\geq C(n+1)(k+L+1)^C$,
$$
\begin{aligned}
&\left|\mathbb E_{\mathrm{WP}}^{g,n}
       \left[\sum_{\gamma\in\mathcal P^{\mathrm{simp}}(X)}U(\ell_\gamma)\right]
 -4\int_0^\infty\frac{\sinh^2(\ell/2)}{\ell}U(\ell)\,\df \ell
 -\sum_{j=1}^{k}\frac{b_{j,n}^{\mathrm{simp}}(U)}{g^j}\right|\\
 &\qquad\leq
 \frac{(n+1)^{k+2}(C(k+L+1))^{C(k+1)}}{g^{k+1}}
 \int_0^\infty\ell|U(\ell)|e^\ell\,\df \ell.
\end{aligned}
$$
\end{proposition}

\begin{proof}
Mirzakhani's integration formula \cite{MirInt} gives
\begin{equation}\label{geo:simple-nonsep}
 \mathbb E_{\mathrm{WP}}^{g,n}
   \left[\sum_{\gamma\text{ non-separating}}U(\ell_\gamma)\right]
 =\int_0^\infty
   \ell U(\ell)\frac{V_{g-1,n+2}(0^n,\ell,\ell)}{V_{g,n}}\,\df\ell.
\end{equation}
Applying the second part of Corollary \ref{geo:ratio} with
$(g_1,p,b)=(g-1,n,2)$, we have
\begin{equation}\label{geo:simple-nonsep-remainder}
\begin{aligned}
 &\left|\int_0^\infty\ell U(\ell)
 \left(\frac{V_{g-1,n+2}(0^n,\ell,\ell)}{V_{g,n}}
 -\sum_{j=0}^k\frac{R_{j,n}^{0,n,2}(\ell,\ell)}{g^j}\right)\df \ell\right|\\
 &\qquad\leq
 \frac{(n+1)^{k+2}(C(k+L+1))^{C(k+1)}}{g^{k+1}}
 \int_0^\infty\ell|U(\ell)|e^\ell\,\df\ell.
\end{aligned}
\end{equation}
The constant term of the non-separating contribution is
$$
 \int_0^\infty\ell U(\ell)
 \left(\frac{\sinh(\ell/2)}{\ell/2}\right)^2\,\df\ell
 =4\int_0^\infty\frac{\sinh^2(\ell/2)}{\ell}U(\ell)\,\df\ell.
$$
For separating geodesics, the integration formula gives
\begin{equation}\label{geo:simple-sep}
\begin{aligned}
 &\mathbb E_{\mathrm{WP}}^{g,n}
 \left[\sum_{\gamma\text{ separating}}U(\ell_\gamma)\right]\\
 &=\sum_{\substack{0\leq g_1\leq g,\ 0\leq p\leq n\\
 1\leq2g_1+p-1\leq\lfloor(2g+n-2)/2\rfloor}}
 2c_\gamma\binom np\int_0^\infty\ell U(\ell)\\
 &\qquad\qquad\times
 \frac{V_{g_1,p+1}(0^p,\ell)V_{g-g_1,n-p+1}(0^{n-p},\ell)}
 {V_{g,n}}\,\df \ell.
\end{aligned}
\end{equation}
Here the factor $2$ counts the two orientations and $c_\gamma\leq1$
is the corresponding coefficient in Mirzakhani's integration formula.
Put $d=2g_1+p-1$. If $d\leq k$,  by the first part of Corollary \ref{geo:ratio}, the ratio  $V_{g-g_1,n-p+1}(0^{n-p},\ell)/V_{g,n}$ has coefficients
$R_{j,n}^{d,n-p,1}(\ell)$ over $g^{-j}$, starting at $j=d$.
Moreover, \eqref{vol:elementary} and Lemma \ref{vol:GruST} give
$$
 V_{g_1,p+1}(0^p,\ell)
 \leq(C(k+1))^{C(k+1)}e^{\ell/2}.
$$
So now we apply the first part of Corollary \ref{geo:ratio} to the large component.
Since $p\leq d+1$, $\binom np\leq(n+1)^p$, and
so using \eqref{geo:power-bookkeeping} and summing over the at most $(k+1)^2$
small types, we obtain
\begin{equation}\label{geo:simple-sep-remainder}
\begin{aligned}
 &\sum_{\substack{g_1\geq0,\ 0\leq p\leq n\\
 1\leq d=2g_1+p-1\leq k}}
 2c_\gamma\binom np
 \left|\int_0^\infty\ell U(\ell)V_{g_1,p+1}(0^p,\ell)\right.\\
 &\qquad\left.{}\times
 \left(\frac{V_{g-g_1,n-p+1}(0^{n-p},\ell)}{V_{g,n}}
 -\sum_{j=d}^k\frac{R_{j,n}^{d,n-p,1}(\ell)}{g^j}\right)\df \ell\right|\\
 &\qquad\leq
 \frac{(n+1)^{k+2}(C(k+L+1))^{C(k+1)}}{g^{k+1}}
 \int_0^\infty\ell|U(\ell)|e^\ell\,\df \ell.
\end{aligned}
\end{equation}

For the remaining separating types, both components have absolute Euler
characteristic larger than $k$. Applying Lemma \ref{geo:tail} to the
case $(g_0,p,b)=(0,0,2)$, Lemma \ref{vol:GruST} and \eqref{vol:elementary} give
\begin{equation}\label{geo:simple-sep-tail}
\begin{aligned}
 &\sum_{\substack{0\leq g_1\leq g,\ 0\leq p\leq n\\
 k<2g_1+p-1\leq(2g+n-2)/2}}
 2c_\gamma\binom np\left|\int_0^\infty\ell U(\ell)\right.\\
 &\qquad\left.{}\times
 \frac{V_{g_1,p+1}(0^p,\ell)V_{g-g_1,n-p+1}(0^{n-p},\ell)}
 {V_{g,n}}\,\df\ell\right|\\
 &\qquad\leq
 \frac{(n+1)^{k+2}(C(k+1))^{C(k+1)}}{g^{k+1}}
 \int_0^\infty\ell|U(\ell)|e^\ell\,\df\ell.
\end{aligned}
\end{equation}
These types therefore contribute no terms of order $g^{-k}$ or larger and lie solely in the error.

For $j\geq1$, the two contributions to the coefficient are explicitly
$$
\begin{aligned}
 b_{j,n}^{\mathrm{simp}}(U)
 ={}&\int_0^\infty\ell U(\ell)R_{j,n}^{0,n,2}(\ell,\ell)\,\df\ell\\
 &+\sum_{\substack{g_1\geq0,\ 0\leq p\leq n\\
 1\leq d=2g_1+p-1\leq j}}
 2c_\gamma\binom np\int_0^\infty\ell U(\ell)\\
 &\qquad\qquad\times V_{g_1,p+1}(0^p,\ell)
 R_{j,n}^{d,n-p,1}(\ell)\,\df\ell.
\end{aligned}
$$
Inserting \eqref{geo:simple-nonsep-remainder} into
\eqref{geo:simple-nonsep}, and \eqref{geo:simple-sep-remainder} and
\eqref{geo:simple-sep-tail} into \eqref{geo:simple-sep} proves the proposition.
\end{proof}

\subsection{The contribution of nonsimple geodesics}\label{subsec:nonsimple}

Let $\mathcal P^{\mathrm{ns}}(X)$ denote the non-simple geodesics in $\mathcal P(X)$. For such a geodesic $\gamma$,
let $Y$ be the subsurface filled by $\gamma$, as described after
Corollary \ref{geo:ratio}.
The surface $Y$ has genus $g_0$, $p$ cusps, and $b$ labelled
geodesic boundary components, counted as boundary copies, with lengths
$\mathbf x=(x_1,\ldots,x_b)$.
In particular, $|\mathbf x|$ counts the common length of coincident
boundary copies twice.
For a filling curve of length at most $L$, we have  
\begin{equation}\label{geo:filling-bounds}
\begin{aligned}
 &|\chi(Y)|=2g_0-2+p+b\leq\frac{2L}{\pi},\\
 &\operatorname{Area}(Y)\leq4L,\qquad |\mathbf x|\leq2L,
\end{aligned}
\end{equation}
by Nie, Wu and Xue \cite[Proposition 59]{NWX}.
We also have
\begin{equation}\label{geo:filling-count}
 \#\{\gamma\text{ filling }Y:\ell_\gamma\leq L\}
 \leq C(2g_0-2+p+b)e^L
\end{equation}
by Buser's counting argument \cite[Lemma 6.6.4]{Buser}.

To perform integration for non-simple geodesics, we require an adaptation of Mirzakhani's integration formula. This can be obtained through a conditional expectation on the subsurface that a non-simple closed geodesic fills (as in Section \ref{sec:volumes}) and then applying Mirzakhani's integration formula to its simple closed geodesic boundaries. This was carried out by Anantharaman and Monk for closed surfaces \cite[Theorem 6.1]{AM23for2/9} and generally by Le Guilloux \cite{Guilloux}.

\begin{lemma}
    We have that
    \begin{equation}
        \begin{aligned}
        \label{geo:kernel}            &\mathbb{E}^{g,n}_{\mathrm{WP}}\left[\sum_{\gamma\in\mathcal{P}^{\mathrm{ns}}(X)}U(\ell_\gamma)\right] \\
            &= \sum_{(g_0,p,b)}\frac{n!}{b!p!}\int_{\mathbb{R}^b_{+}}
 \frac{1}{V_{g,n}}
 \left(\int_{\mathcal M_{g_0,p+b}(0^p,\mathbf x)}
       \sum_{\gamma\,\mathrm{filling}}U(\ell_\gamma(Y))\,\df Y\right)\Theta^{(g_0,p,b)}(\mathbf{x})\df \mathbf{x},
        \end{aligned}
        \end{equation}
    where
        $$\Theta^{(g_0,p,b)}(\mathbf{x})=\sum_{\Gamma\in\mathcal{A}_{g_0,p,b}}\frac{c_\Gamma}{\,p_1!\cdots p_r!}\prod_{i=1}^b x_i
 \prod_{j=1}^rV_{g_j,p_j+b_j}(0^{p_j},\mathbf x_{I_j}).$$
  The first summation is over admissible signatures $(g_0,p,b)$ for a filled subsurface. The next summation is over primitive oriented geodesics filling $Y$. The set $\mathcal{A}_{g_0,p,b}$ is the collection of complementary configurations possible for when $Y$ has genus $g_0$, $p$ cusps and $b$ geodesic boundaries as defined in Section \ref{sec:volumes}. The constant $c_\Gamma\in (0,1]$ depends only upon a given configuration, and the $\mathbf{x}_{I_j}$ form the partition of $\mathbf{x}$ among the corresponding boundaries of the subsurfaces in the configuration. We use the convention $V_{0,2}(x_i,x_j)=x_i^{-1}\delta(x_i-x_j)$.
\end{lemma}


For a pair of boundary geodesics with the same geodesic image, the formal factor
$
 V_{0,2}(x_i,x_j)=x_i^{-1}\delta(x_i-x_j),
$
where $\delta$ is the Dirac distribution is a convention so that 
$
x_ix_jx_i^{-1}\delta(x_i-x_j)\,dx_i\,dx_j=y\,dy,
$
if $y$ is their common length. Thus annular pairs are integrated out before applying any volume
estimate to \eqref{geo:kernel}.  Their pairings form a finite matching of
the $b$ boundary labels. With $m$ pairs, the remaining integral has
$b-m$ independent length variables and $b-m$ twist factors.


We now prove an expansion for the non-simple closed geodesics analogous to \cite[Proposition 2.10]{HMT}.

\begin{proposition}\label{geo:nonsimple}
Let $U$ be a bounded continuous function on
$(0,\infty)$ vanishing for $\ell>L$, with $L\geq1$. Then there are coefficients
$b_{j,n}^{\mathrm{ns}}(U)$, $j\geq1$, independent of $g$, such that
$$
\begin{aligned}
&\left|\mathbb E_{\mathrm{WP}}^{g,n}
       \left[\sum_{\gamma\in\mathcal P^{\mathrm{ns}}(X)}U(\ell_\gamma)\right]
       -\sum_{j=1}^{k}\frac{b_{j,n}^{\mathrm{ns}}(U)}{g^j}\right|\\
 &\qquad\leq
 \frac{(n+1)^{k+2}(C(k+L+1))^{C(k+L+1)}}{g^{k+1}}\|U\|_\infty
\end{aligned}
$$
for every integer $k\geq1$ and $g\geq C(n+1)(k+L+1)^C$.
\end{proposition}

\begin{proof}
By \eqref{geo:filling-bounds}, only filled subsurfaces $Y\simeq S_{g_0,p,b}$ with
$$
 1\leq s=2g_0-2+p+b\leq\frac{2L}{\pi},\qquad |\mathbf x|\leq2L
$$
contribute.  In particular, $Y\neq X$. For each annular pairing in a configuration $\Gamma$, integrate
out its Dirac factors in \eqref{geo:kernel}. If there are $m$ pairs,
write the remaining lengths as $\mathbf y\in(0,\infty)^{b-m}$ and the
full boundary vector as $\mathbf x=\mathbf x(\mathbf y)$. The length and
twist measure is $\prod_{\nu=1}^{b-m}y_\nu\,d\mathbf y$. 
By \eqref{geo:filling-count}, \eqref{vol:elementary} and Lemma \ref{vol:GruST},
\begin{equation}\label{geo:core-integral}
\begin{aligned}
 &\left|\int_{\mathcal M_{g_0,p+b}(0^p,\mathbf x)}
 \sum_{\gamma\,\mathrm{filling}}U(\ell_\gamma(Y))\,\df Y\right|\\
 &\qquad\leq CL e^L\|U\|_\infty
 V_{g_0,p+b}(0^p,\mathbf x)\mathbf1_{\{|\mathbf x|\leq2L\}}\\
 &\qquad\leq(CL)^{CL}e^{L+|\mathbf x|/2}\|U\|_\infty
 \mathbf1_{\{|\mathbf x|\leq2L\}}.
\end{aligned}
\end{equation}
We also have
\begin{equation}\label{geo:length-integral}
 \int_{\{|\mathbf x(\mathbf y)|\leq2L\}}
 \prod_{\nu=1}^{b-m}y_\nu\,\df\mathbf y
 \leq(1+2L)^{2(b-m)}\leq(1+2L)^{2b}.
\end{equation}

Now, we first consider configurations having a complementary component with
absolute Euler characteristic at least $2g-2+n-k$.
This component is unique.
Re-label it as component $1$ and order the other components by their
smallest boundary label. Set
$$
 d=2g-2+n-(2g_1-2+p_1+b_1)\leq k.
$$
 Lemma \ref{geo:cusp-budget} gives
$$
 s\leq d\leq k,\qquad b_1\leq d+2\leq3d,\qquad n-p_1\leq d+1.
$$
The first part of
Corollary \ref{geo:ratio} expands $V_{g_1,p_1+b_1}(0^{p_1},\mathbf{x}_{I_1})/V_{g,n}$ with remainder term of order $g^{-k-1}$.
The total complexity of the other stable components is $d-s$, and hence
\eqref{vol:elementary} and Lemma \ref{vol:GruST} give
$$
 \prod_{i\geq2,\,2g_i+p_i+b_i\geq 3}
 V_{g_i,p_i+b_i}(0^{p_i},\mathbf x_{I_i})
 \leq(C(k+1))^{C(k+1)}
 e^{\frac12\sum_{i\geq2,\,2g_i+p_i+b_i\geq 3}|\mathbf x_{I_i}|}.
$$
Combining Corollary \ref{geo:ratio} with \eqref{geo:power-bookkeeping},
\eqref{geo:core-integral}, and \eqref{geo:length-integral}, we obtain
\begin{equation}\label{geo:kernel-error}
\begin{aligned}
 &\sum_{\substack{(g_0,p,b),\,\Gamma\in\mathcal{A}_{g_0,p,b}\\1\leq s\leq d\leq k}}
 \frac{c_\Gamma}{b!}\frac{n!}{p!\,p_1!\cdots p_r!}
 \left|\int_{(0,\infty)^{b-m}}\right.\\
 &\quad\times\left(\int_{\mathcal M_{g_0,p+b}(0^p,\mathbf x)}
 \sum_{\gamma\,\mathrm{filling}}U(\ell_\gamma(Y))\,\df Y\right)
 \prod_{\substack{
     i\geq2,\\2g_i+p_i+b_i\geq 3}}
 V_{g_i,p_i+b_i}(0^{p_i},\mathbf x_{I_i})\\
 &\quad\times\left(
 \frac{V_{g_1,p_1+b_1}(0^{p_1},\mathbf x_{I_1})}{V_{g,n}}
 -\sum_{j=d}^k\frac{R_{j,n}^{d,p_1,b_1}(\mathbf x_{I_1})}{g^j}
 \right)\left.\prod_{\nu=1}^{b-m}y_\nu\,\df \mathbf y\right|\\
 &\qquad\leq
 \frac{(n+1)^{k+2}(C(k+L+1))^{C(k+L+1)}}{g^{k+1}}
 \|U\|_\infty.
\end{aligned}
\end{equation}
Here the number of types of filled subsurfaces, pairings, and small
complementary types is absorbed into the displayed constant.
The power $(n+1)^{k+2}$ follows from \eqref{geo:power-bookkeeping}.
The remaining length factors are absorbed using $|\mathbf x|\leq2L$
and $b\leq \frac{2L}{\pi}+2$.

For all remaining configurations, including those with $s>k$, combining
Lemma \ref{geo:tail}, Lemma \ref{vol:GruST}, \eqref{vol:elementary},
\eqref{geo:core-integral} and \eqref{geo:length-integral}, we have
\begin{equation}\label{geo:nonsimple-tail}
\begin{aligned}
 &\sum_{\substack{(g_0,p,b),\,\Gamma\in\mathcal{A}_{g_0,p,b}\\
 \max_i(2g_i-2+p_i+b_i)\leq2g-2+n-k-1}}
 \frac{c_\Gamma}{b!}\frac{n!}{p!\,p_1!\cdots p_r!}
 \left|\int_{(0,\infty)^{b-m}}\right.\\
 &\quad\times\left(\int_{\mathcal M_{g_0,p+b}(0^p,\mathbf x)}
 \sum_{\gamma\,\mathrm{filling}}U(\ell_\gamma(Y))\,\df Y\right)
 \frac{\prod_{2g_i+p_i+b_i\geq 3}
 V_{g_i,p_i+b_i}(0^{p_i},\mathbf x_{I_i})}{V_{g,n}}\\
 &\quad\times\left.\prod_{\nu=1}^{b-m}y_\nu\,\df \mathbf y\right|\\
 &\qquad\leq
 \frac{(n+1)^{k+2}(C(k+L+1))^{C(k+L+1)}}{g^{k+1}}
 \|U\|_\infty.
\end{aligned}
\end{equation}
Thus all these configurations contribute to the remainder terms.

For $j\geq1$, the contributing coefficient is
$$
\begin{aligned}
 b_{j,n}^{\mathrm{ns}}(U)
 ={}&\sum_{\substack{(g_0,p,b),\,\Gamma\in\mathcal{A}_{g_0,p,b}\\1\leq s\leq d\leq j}}
 \frac{c_\Gamma}{b!}\frac{n!}{p!\,p_1!\cdots p_r!}
 \int_{(0,\infty)^{b-m}}\\
 &\quad\times\left(\int_{\mathcal M_{g_0,p+b}(0^p,\mathbf x)}
 \sum_{\gamma\,\mathrm{filling}}U(\ell_\gamma(Y))\,\df Y\right)
 R_{j,n}^{d,p_1,b_1}(\mathbf x_{I_1})\\
 &\quad\times\prod_{i\geq2,\,2g_i+p_i+b_i\geq 3}
 V_{g_i,p_i+b_i}(0^{p_i},\mathbf x_{I_i})
 \prod_{\nu=1}^{b-m}y_\nu\,\df \mathbf y.
\end{aligned}
$$
Substituting \eqref{geo:kernel-error} into the sum of
\eqref{geo:kernel} over configurations with $d\leq k$, and adding
\eqref{geo:nonsimple-tail}, proves the proposition.
\end{proof}

\subsection{Estimate on powers of the test function}

Let $f$ be the fixed test function in Section \ref{sec:trace formula}. For any integer $t\geq1$,
$\widehat{f^t}=(\widehat f)^{*t}$, and hence
$$
 \operatorname{supp}\widehat{f^t}\subset[-t,t],\qquad
 \|\widehat{f^t}\|_\infty
 \leq\|\widehat f\|_\infty\|\widehat f\|_1^{t-1}\leq C^t.
$$
Define
\begin{equation}\label{geo:Gt}
 G_t(\ell)=\sum_{m=1}^{\infty}
              \frac{\ell\widehat{f^t}(m\ell)}{2\sinh(m\ell/2)}.
\end{equation}
This function is supported in $[0,t]$.  Since $\sinh u\geq u$, we have 
$$
 |\ell G_t(\ell)|
 \leq \ell C^t\sum_{m\leq t/\ell}\frac1m
 \longrightarrow0,\quad \ell\to 0^+,
$$
and
\begin{equation}\label{geo:simple-test-norm}
\begin{aligned}
\int_0^t\ell|G_t(\ell)|e^\ell\,\df \ell
 &\leq C^te^t\sum_{m\geq1}\frac1m\int_0^{t/m}\ell\,\df \ell
 \leq C^te^t t^2.
\end{aligned}
\end{equation}
Thus Proposition \ref{geo:simple} applies to $G_t$.

A classic result in hyperbolic geometry (see for example \cite{Buser}, Theorem 4.2.2) states that every primitive nonsimple closed
geodesic $\gamma$ satisfies $\ell_\gamma\geq\ell_*=4\operatorname{arcsinh}1$. Hence
$G_t(\ell_\gamma)=R_t(\ell_\gamma)$, where
$$
 R_t(\ell)=\sum_{1\leq m\leq\lceil t/\ell_*\rceil}
             \frac{\ell\widehat{f^t}(m\ell)}{2\sinh(m\ell/2)}.
$$
The summand extends smoothly across zero, and
\begin{equation}\label{geo:nonsimple-test-norm}
 \|R_t\|_\infty\leq C^t C(t+1).
\end{equation}
Proposition \ref{geo:nonsimple} therefore applies to $R_t$.

Set
$$
 \mathcal G_{g,n}(t)=\frac1g\mathbb E_{\mathrm{WP}}^{g,n}
      \left[\sum_{\gamma\in\mathcal P(X)}G_t(\ell_\gamma)\right]
$$ to be
the normalized Weil--Petersson expectation of the geodesic term in
\eqref{eq:corrected-selberg} with test function $f^t$ or \eqref{eq:corrected-geometric-definition} for $\widetilde{h}(x)=x^{t-1}$.
For $q>t\geq1$, applying Proposition \ref{geo:simple} to $G_t$ and Proposition \ref{geo:nonsimple} to $R_t$ with $k=q-1$, $L=t$, and using the estimates \eqref{geo:simple-test-norm}--\eqref{geo:nonsimple-test-norm}, 
there are coefficients $c_{i,n}^t$, independent of $g$, such that
\begin{equation}\label{geo:moment-expansion}
 \left|\mathcal G_{g,n}(t)-\sum_{i=1}^{q}\frac{c_{i,n}^t}{g^i}\right|
 \leq\frac{(Cq)^{Cq}(n+1)^{q+1}}{g^{q+1}},
 \qquad g\geq C(n+1)q^C.
\end{equation}
The leading coefficient is 
\begin{equation}\label{geo:first-coefficient}
 c_{1,n}^t=2\int_0^\infty\sum_{m=1}^{\infty}
   \frac{\sinh^2(\ell/2)}{\sinh(m\ell/2)}\widehat{f^t}(m\ell)\,\df\ell.
\end{equation}
The coefficients with $i\geq2$ combine the coefficient of order $i-1$
from Proposition \ref{geo:simple} and \ref{geo:nonsimple}.

\begin{theorem}\label{thm:moments}
There is a family  $\{a_{i,n}^t\}_{i\geq0}$, independent of $g$ and $q$
such that
$$
\left|\avgzerotrace{f^t(\sqrt{\Delta_X-1/4})}-\sum_{i=0}^{q}\frac{a_{i,n}^t}{g^i}\right|
\leq\frac{(C q)^{C q}(n+1)^{q+1}}{g^{q+1}}
$$
for $q>t\geq1$ and $g\geq C(n+1)q^{C}$.
The first two coefficients are
$$
\begin{aligned}
a_{0,n}^t
 &=\int_{\mathbb R}f(r)^t r\tanh(\pi r)\,\df r,\\
a_{1,n}^t
 &=\left(\frac n2-1\right)
 \int_{\mathbb R}f(r)^t r\tanh(\pi r)\,\df r\\
 &\quad+p_n(x^t)+2\int_0^\infty\sum_{m\geq1}
 \frac{\sinh^2(\ell/2)}{\sinh(m\ell/2)}
 \widehat{f^t}(m\ell)\,\df\ell.
\end{aligned}
$$
\end{theorem}
\begin{proof}
By \eqref{eq:T-geometric},
$$\begin{aligned}
 &\avgzerotrace{f^t(\sqrt{\Delta_X-1/4})}\\
 =&\left(1+\frac{n/2-1}{g}\right)
 \int_{\mathbb R}f(r)^t r\tanh(\pi r)\,\df r+\mathcal G_{g,n}(t)+\frac{p_n(x^t)}g.
 \end{aligned}
$$
This along with \eqref{geo:moment-expansion} and
\eqref{geo:first-coefficient} gives the expansion and the first
two coefficients. For $i\geq2$, we have $a_{i,n}^t=c_{i,n}^t$.
\end{proof}

\begin{corollary}\label{cor:uniform-bound}
There are constants $C_0,C>0$, depending only on $f$, such that
$$
 \left|\avgzerotrace{h(f(\sqrt{\Delta_X-1/4}))}\right|
 \leq C\|\widetilde h\|_{[0,f(i/2)]}
$$
for $h=x\widetilde h$ with $\widetilde h\in C([0,f(i/2)])$ and
$g\geq C_0(n+1)$.
\end{corollary}

\begin{proof}
Since $G_1\geq0$ is supported in $[0,1]$, only simple geodesics
contribute to $\mathcal G_{g,n}(1)$.
For the non-separating contribution, apply
\eqref{geo:simple-nonsep} and Lemma \ref{vol:adjacent};
for the separating contribution, apply
\eqref{geo:simple-sep} and Lemma \ref{geo:tail} with
$(g_0,p,b,k)=(0,0,2,0)$.
Together with \eqref{vol:elementary} and
\eqref{geo:simple-test-norm}, these give
$$
\begin{aligned}
 0\leq\mathcal G_{g,n}(1)
 &\leq \frac Cg\left(1+\frac{(n+1)^2}{g}\right)
 \int_0^1\ell G_1(\ell)e^\ell\,\df \ell\\
 &\leq C\left(\frac1g+\frac{(n+1)^2}{g^2}\right).
\end{aligned}
$$
Thus \eqref{eq:T-geometric} and $|p_n(x)|\leq C_fn$ give
$\left|\avgzerotrace{f(\sqrt{\Delta_X-1/4})}\right|\leq C$
for $g\geq C_0(n+1)$.
Taking expectations in Lemma \ref{lem:corrected-continuity} and dividing by $g$,
we obtain
$$
\begin{aligned}
& \left|\avgzerotrace{h(f(\sqrt{\Delta_X-1/4}))}\right|\\
\leq  &\|\widetilde h\|_{[0,f(i/2)]}
 \left(\avgzerotrace{f(\sqrt{\Delta_X-1/4})}+C_f\frac{g+n}{g}\right)\\
\leq & C\|\widetilde h\|_{[0,f(i/2)]}
\end{aligned}
$$
as desired.
\end{proof}

\section{From moment expansions to a smooth master inequality}\label{sec:master}

We now extend the expansion of averaged $0$-trace from polynomials to smooth functions. The coefficients in the expansion then extend to compactly supported distributions which we can then compute the support of.

Recall from \eqref{eq:v2-def} that, for
$h(x)=x\widetilde h(x)$ with
$\widetilde h\in C([0,f(i/2)])$,
$$
\begin{aligned}
&\avgzerotrace{h(f(\sqrt{\Delta_X-1/4}))}\\
 =&\frac1g\mathbb E_{\mathrm{WP}}^{g,n}
 \left[\sum_{j\geq0}h(f(r_j))\right]-v_2(h;g,n).
\end{aligned}
$$
Here we use the continuous extension constructed in
Lemma \ref{lem:corrected-continuity}, and $v_2(h;g,n)$ is the
scattering term given by \eqref{eq:v2-formula}.
Corollary \ref{cor:uniform-bound} gives
\begin{equation}\label{eq:poly-apriori}
 \left|\avgzerotrace{h(f(\sqrt{\Delta_X-1/4}))}\right|\leq C\|\widetilde h\|_{[0,f(i/2)]},
 \quad g\geq C_0(n+1).
\end{equation}
Thus $\widetilde h\mapsto \avgzerotrace{h(f(\sqrt{\Delta_X-1/4}))}$ is a bounded
linear functional on $C([0,f(i/2)])$.
Theorem \ref{thm:moments} gives coefficients
$a_{i,n}^{t}$, independent of $g$, such that
\begin{equation}\label{eq:poly-moments}
\begin{aligned}
 &\left|\avgzerotrace{f^t(\sqrt{\Delta_X-1/4})}-\sum_{i=0}^{k}\frac{a_{i,n}^{t}}{g^i}\right|
 \leq \frac{(Ck)^{Ck}(n+1)^{k+1}}{g^{k+1}},\\
 &\qquad\qquad\qquad k>t\geq1,\quad g\geq (Ck)^C(n+1).
\end{aligned}
\end{equation}
%


\begin{proposition}\label{prop:loss-polynomial-master}
There are constants $C,c$ that only depend on $f$ such that for any
integer $q\geq1$ and any polynomial
$\widetilde h$ of degree at most $q-1$, with $h=x\widetilde h$, 
$$\begin{aligned}
& \left|\avgzerotrace{h(f(\sqrt{\Delta_X-1/4}))}-v_0(h)-\frac{v_{1,n}(h)}g\right|\\
 \leq& \frac{Cq^c(n+1)^2}{g^2}\|\widetilde h\|_{[0,f(i/2)]},
 \qquad g\geq C_0(n+1),
 \end{aligned}
$$
where
$$
 v_0(h)=\sum_{t=0}^{q-1}s_ta_{0,n}^{t+1},\qquad
 v_{1,n}(h)=\sum_{t=0}^{q-1}s_ta_{1,n}^{t+1},
$$
if $\widetilde h(x)=\sum_{t=0}^{q-1}s_tx^t$.
\end{proposition}
\begin{proof}
We use the polynomial argument of \cite[Lemma 3.1]{HMT},
keeping track of the dependence on $n$.
Assume that $\|\widetilde h\|_{[0,f(i/2)]}=1$ and set $k=q+1$.
The Markov brothers' inequality ( see, e.g.
\cite[Lemma 4.2]{MdS} or \cite[Lemma 4.1]{CGVT}) on $[0,f(i/2)]$ gives
$|s_t|=|\widetilde h^{(t)}(0)|/t!
 \leq (2q^2/f(i/2))^t/t!$.
Thus $\sum_{t=0}^{q-1}|s_t|\leq(Cq)^{Cq}$.
For
$$
 P_n(u)=\sum_{i=0}^k
 \left(\sum_{t=0}^{q-1}s_t a_{i,n}^{t+1}\right)u^i,
$$
\eqref{eq:poly-moments} gives
\begin{equation}\label{eq:poly-approximation}\begin{aligned}
&\left|\avgzerotrace{h(f(\sqrt{\Delta_X-1/4}))}-P_n(1/g)\right|\\
 \leq& (Ck)^{Ck}\left(\frac{n+1}{g}\right)^{k+1},
 \quad g\geq(Ck)^C(n+1).\end{aligned}
\end{equation}

Take $g_0=\lceil(Ak)^D(n+1)\rceil$, with $A,D$ sufficiently
large so that $g_0\geq 4k^2$ and then for $g\geq g_0$, the right-hand side of \eqref{eq:poly-approximation}
is at most
$(n+1)^2/g^2$.
Together with \eqref{eq:poly-apriori}, this gives $|P_n(1/g)|\leq C$ for every
integer $g\geq g_0$. Applying \cite[Lemma 4.1 and (4.2)]{MdS} on $[0,1/g_0]$ and
using $g_0\leq Ck^D(n+1)$, we obtain 
\begin{equation}\label{eq:poly-derivatives}
\begin{aligned}
 |P_n(0)|&\leq C,\\
 |P_n'(0)|&\leq Ck^2g_0\leq Cq^c(n+1),\\
 \|P_n''\|_{[0,1/g_0]}
 &\leq Ck^4g_0^2\leq Cq^{2c}(n+1)^2.
\end{aligned}
\end{equation}
Since $P_n(0)=v_0(h)$ and $P_n'(0)=v_{1,n}(h)$,
Taylor's formula, \eqref{eq:poly-approximation} and \eqref{eq:poly-derivatives} give that for $g\geq g_0$,
$$
\begin{aligned}
 &\left|\avgzerotrace{h(f(\sqrt{\Delta_X-1/4}))}-v_0(h)-\frac{v_{1,n}(h)}{g}\right|\\
 \leq &\left|\avgzerotrace{h(f(\sqrt{\Delta_X-1/4}))}-P_n(1/g)\right|
       +\frac{\|P_n''\|_{[0,1/g_0]}}{2g^2}\\
 \leq &\frac{Cq^{2c}(n+1)^2}{g^2}.
\end{aligned}
$$
For $C_0(n+1)\leq g<g_0$, \eqref{eq:poly-apriori} and the first two
bounds in \eqref{eq:poly-derivatives} give an error of at most $C(1+k^2g_0/g)$.
Since $g_0/g\geq1$ and $g_0\leq Cq^D(n+1)$, this is also
bounded by $Cq^c(n+1)^2/g^2$.
\end{proof}

For polynomial $\widetilde h$, with $h=x\widetilde h$,
Theorem \ref{thm:moments} gives the explicit formulae
\begin{equation}\label{eq:v0-v1}
\begin{aligned}
 v_0(h)&=\int_{\mathbb R}h(f(r))r\tanh(\pi r)\,\df r,\\
 v_{1,n}(h)&=\left(\frac n2-1\right)v_0(h)+p_n(h)\\
 &\quad+\int_0^\infty\sum_{m\geq1}
 \frac{2\sinh^2(\ell/2)}{\sinh(m\ell/2)}
 \widehat{h\circ f}(m\ell)\,\df\ell.
\end{aligned}
\end{equation}
Comparing \eqref{eq:v0-v1} with \cite[Lemma 3.1]{HMT}, for every polynomial $\widetilde h$ and $h=x\widetilde h$, we have \begin{equation}\label{eq:closed-first-correction}
 v_{1,n}(h)-\frac n2v_0(h)-p_n(h)=\nu_1(\widetilde h).
\end{equation}

We now pass from polynomials to smooth functions as in the proof of
\cite[Proposition 3.2]{HMT}, following
the argument of \cite[Theorem 7.1]{CGVT}.

\begin{proposition}\label{prop:smooth-master-loss}
There exists a constant $C>0$ and an integer $m\geq1$, depending only on $f$,
such that, for any $\widetilde h\in C^\infty([0,f(i/2)])$, with
$h=x\widetilde h$ and
$w(\theta)=\widetilde h\bigl(\frac{f(i/2)}2(1+\cos\theta)\bigr)$,
$$
\begin{aligned}
&\left|\avgzerotrace{h(f(\sqrt{\Delta_X-1/4}))}-v_0(h)-g^{-1}v_{1,n}(h)\right|\\
 \leq&\frac{C (n+1)^2}{g^2}
 \bigl(\|w^{(m)}\|_{[0,2\pi]}+
       \|\widetilde h\|_{[0,f(i/2)]}\bigr),
 \qquad g\geq C_0(n+1).
\end{aligned}
$$
Here $\widetilde h\mapsto v_0(x\widetilde h)$ and
$\widetilde h\mapsto v_{1,n}(x\widetilde h)$ extend uniquely to continuous
linear functionals on $C^\infty([0,f(i/2)])$, with its usual smooth
topology. Viewed as distributions on $\mathbb R$, their supports are
contained in $[0,f(i/2)]$.
\end{proposition}
\begin{proof}
The integral in \eqref{eq:v0-v1} gives the extension of $v_0$.
The bound for $P_n'(0)$ in \eqref{eq:poly-derivatives}, gives
$$
 |v_{1,n}(x\widetilde h)|
 \leq Cq^c(n+1)\|\widetilde h\|_{[0,f(i/2)]}.
$$
For each fixed $n$, \cite[Lemma 4.7]{CGVT}, after an affine
change of interval, gives the asserted extension of $v_{1,n}$.

First suppose that $\widetilde h$ is a polynomial and write
$w(\theta)=\sum_{j=0}^J b_j\cos(j\theta)$.
We now apply the Chebyshev expansion used in the proof of
\cite[Proposition 3.2]{HMT}, with
$x=f(i/2)(1+\cos\theta)/2$.
For the term of degree $j$, Proposition \ref{prop:loss-polynomial-master}  with $q=j+1$
bounds the error by $C(j+1)^c(n+1)^2/g^2$ times the absolute
value of the corresponding cosine coefficient $b_j$ of $w$. We have $|b_0|\leq\|\widetilde h\|_{[0,f(i/2)]}$ and, by $m$
integrations by parts, $|b_j|\leq2j^{-m}\|w^{(m)}\|_{[0,2\pi]}$ for $j\geq1$.
Choosing $m>c+2$ and summing gives the stated inequality,
with $C$ independent of $g$ and $n$.  Since polynomials are dense in $C^\infty([0,f(i/2)])$, with \eqref{eq:poly-apriori}
and by the continuity of $v_0$ and $v_{1,n}$, the estimate extends to smooth
$\widetilde h$.
\end{proof}

Following \cite[Lemma 3.3]{HMT}, we separate the term   $h(f(i/2))$
from the geodesic integral in \eqref{eq:v0-v1}.

\begin{lemma}\label{lem:first-correction-support}
Let $\widetilde h\in C^\infty([0,f(i/2)])$ and $h=x\widetilde h$.
If $h$ vanishes on a neighborhood of $[0,f(0)]$, then
$$
 v_0(h)=0,\qquad v_{1,n}(h)=h(f(i/2)).
$$
\end{lemma}

\begin{proof}
Since $f(\mathbb R)\subset[0,f(0)]$, both $v_0(h)$ and $p_n(h)$ vanish. By \eqref{eq:closed-first-correction},
$v_{1,n}(h)=\nu_1(\widetilde h)+(n/2)v_0(h)+p_n(h)$, first for
polynomials and then by continuity.
The proof of \cite[Lemma 3.3]{HMT} shows that
$\widetilde h\mapsto\nu_1(\widetilde h)-h(f(i/2))$
is supported in $[-f(0),f(0)]$.
Choose a smooth extension of $\widetilde h$ to $\mathbb R$ that
vanishes on $(-\infty,0]$. The support inclusion then gives
$$\nu_1(\widetilde h)=h(f(i/2))$$
as desired.
\end{proof}
\section{The optimal spectral gap}\label{sec:conclusion}

We now complete the proof of Theorem \ref{thm:main} for small
$0<\epsilon<1/4$.
\begin{proof}[Proof of Theorem \ref{thm:main}]
Fix $0<\epsilon<1/4$. Since $f(it)$ is strictly increasing for
$t>0$, we may choose $h\in C^\infty([0,f(i/2)])$ with
$0\leq h\leq1$, vanishing on a neighborhood of $[0,f(0)]$
and equal to $1$ on $[f(i\sqrt{\epsilon}),f(i/2)]$.
Set $\widetilde h(x)=h(x)/x$, extended by zero near $x=0$. We can also ensure that $h$ is chosen such that for $w$ as in Proposition \ref{prop:smooth-master-loss},
    $$\|w^{(m)}\|_{[0,2\pi]} \leq c_m\epsilon^{-m},$$
for some $c_m>0$ depending only on $m$ (see for example the proof of \cite[Theorem 1.1]{HMT} or \cite[Lemma 4.10]{CGVT}).

By construction and Markov's inequality,
    \begin{align*}
&\mathbb{P}_{\mathrm{WP}}^{g,n}\left(X:\lambda_1(X)<\frac{1}{4}-\epsilon\right)\\ 
\leq &\mathbb{P}_{\mathrm{WP}}^{g,n}\left(X:\sum_{j=0}^\infty h(f(r_j))-h(f(i/2))\geq 1\right)\\
        \leq& \mathbb{E}_{\mathrm{WP}}^{g,n}\left[\left|\sum_{j=0}^\infty h(f(r_j))-h(f(i/2))\right|\right]\\
        =& \left|\mathbb E_{\mathrm{WP}}^{g,n}\left[\zerotrace\bigl(h(f(\sqrt{\Delta_X-1/4}))\bigr)\right]  +g v_2(h;g,n)-h(f(i/2))\right|,
    \end{align*}
where $v_2(h;g,n)$ is defined in \eqref{eq:v2-formula}. Since $h(f(r))=0$ for all $r\in\mathbb{R}$, $v_2(h;g,n) = 0$. So, by Proposition \ref{prop:smooth-master-loss} and Lemma \ref{lem:first-correction-support} we have
    \begin{align*}
&\mathbb{P}_{\mathrm{WP}}^{g,n}\left(X:\lambda_1(X)<\frac{1}{4}-\epsilon\right)\\
\leq& \left|\mathbb E_{\mathrm{WP}}^{g,n}\left[\zerotrace\bigl(h(f(\sqrt{\Delta_X-1/4}))\bigr)\right]-h(f(i/2))\right|\\
\leq& \frac{C(n+1)^2(1+\epsilon^{-m})}{g}.
    \end{align*}
The result now follows for any $\epsilon^{-1}=o((g/(1+n^2))^{1/m})$ hence we can take $\varepsilon=((1+n^2)/g)^\delta$ for $\delta>0$ sufficiently small.
\end{proof}
\begin{remark} While we chose $h$ such that it vanishes at $f(0)$, and $h(f(0))$ multiplies $\operatorname{Tr}(\Phi_X)$, the estimates on $\operatorname{Tr}(\Phi_X)$ in the proof of Lemma \ref{lem:corrected-continuity} are necessary. In fact it is essential for the proof to establish a priori that the $0$-trace in Lemma \ref{lem:corrected-continuity} extends continuously to a functional acting on test functions living in the space $C[0, f(i/2)]$, independently of the test function we eventually choose.
\end{remark}

\bibliographystyle{alpha}
\bibliography{sections/references}
\end{document}